\documentclass[11pt,letterpaper]{article}

\usepackage[T1]{fontenc}
\usepackage{lmodern}
\usepackage[hmargin=1.1in,vmargin=1in,footskip=0.45in]{geometry}
\usepackage{amsmath,amsfonts,amssymb,mathtools,amsthm}
\usepackage{microtype}
\usepackage{needspace}
\usepackage{graphicx,tikz}
\usepackage{array,booktabs}
\usepackage[font=small,labelfont=bf]{caption}
\usepackage[round,authoryear]{natbib}
\usepackage{xurl}
\usepackage{hyperref}

\definecolor{linkblue}{HTML}{164B74}
\hypersetup{
  pdftitle={Sharp minimax rates for estimating Gaussian mixture scores under tail constraints},
  pdfauthor={Jingbo Liu},
  pdfsubject={Gaussian mixture score estimation},
  pdfkeywords={empirical Bayes, Gaussian location mixtures, minimax risk,
    score estimation, tail constraints, Tweedie's formula},
  colorlinks=true,linkcolor=linkblue,citecolor=linkblue,urlcolor=linkblue,
  bookmarksnumbered=true,bookmarksdepth=2
}
\providecommand{\doi}[1]{\href{https://doi.org/#1}{\nolinkurl{doi:#1}}}

\theoremstyle{plain}
\newtheorem{theorem}{Theorem}
\newtheorem{lemma}[theorem]{Lemma}
\newtheorem{corollary}[theorem]{Corollary}
\newtheorem{proposition}[theorem]{Proposition}
\theoremstyle{definition}
\newtheorem{assumption}{Assumption}

\theoremstyle{remark}
\newtheorem{remark}{Remark}
\newcommand{\E}{\mathbb E}
\newcommand{\Prob}{\mathbb P}
\newcommand{\R}{\mathbb R}
\DeclareMathOperator*{\argmin}{arg\,min}
\DeclareMathOperator{\Cov}{Cov}

\DeclareMathOperator{\Proj}{Proj}

\title{Sharp minimax rates for estimating\\
  Gaussian mixture scores under tail constraints}
\author{Jingbo Liu}
\date{}

\makeatletter
\renewcommand{\maketitle}{%
  \begin{center}
    {\LARGE\bfseries\@title\par}
    \vspace{1em}
    {\large\@author\par}
    \vspace{.3em}
    {\small Department of Statistics, University of Illinois Urbana-Champaign\par
    \href{mailto:jingbol@illinois.edu}{\texttt{jingbol@illinois.edu}}\par}
  \end{center}}
\makeatother

\begin{document}
\maketitle

\begin{abstract}
Consider estimating the score of a $d$-dimensional Gaussian location mixture
from $n$ independent observations with standard Gaussian noise, when the
mixing variable $U$ satisfies $\E\Phi(\|U\|/\sigma)\le2$ or the same bound
in every unit direction. Here $\Phi$ is continuous, nondecreasing and
unbounded, with $\Phi(0)=1$, and $\log\Phi$ is convex on the logarithmic
scale and grows at most quadratically. Let $h\coloneqq n/\sigma^d$, let $r$ solve
$r^d\Phi(r)=h$, and set $B\coloneqq1+\log(\Phi(r)/\Phi(r/2))$. Uniformly
over $n\ge1$ and $\sigma\ge1$, the minimax integrated squared score error,
which by Tweedie's formula equals the minimax individual regret of
empirical Bayes denoising, is of order $\min\{1,B^{1+d/2}/\Phi(r)\}$.
An explicit estimator attains this rate using clipped logarithmic
gradients of weighted polynomial fits on a grid of cubes, controlled by a
projected interpolation inequality. The lower bound relates the Bayes
score risk to posterior variances of binary coefficients in Hermite
perturbations of a Gaussian mixing law. For power moments,
$\Phi(u)\coloneqq1+u^p$ with $p>0$, the rate is $\min\{1,h^{-p/(p+d)}\}$, answering
a question of Polyanskiy and Wu. For exponential moments,
$\Phi(u)\coloneqq e^{u^\alpha}$ with $0<\alpha\le2$, it is
$\min\{1,h^{-1}\log^{1+d/2+d/\alpha}(e+h)\}$, so the logarithmic exponent
is $1+d$ for sub-Gaussian tails and $1+3d/2$ for exponential tails.


\end{abstract}

\section{Introduction}\label{sec:intro}

\subsection{Problem and main results}\label{sec:problem}
Let $Y\coloneqq U+Z$, where $U\sim\mu$ on $\R^d$ and $Z\sim N(0,I_d)$ are
independent, and let $p_\mu$ denote the density of $Y$. From $n$
independent copies of $Y$, with $\mu$ unknown, we estimate the score
$\nabla\log p_\mu$ under integrated squared error loss. Tweedie's formula
\citep[see][for the scalar case]{Efron11} expresses the Bayes denoiser
as $y+\nabla\log p_\mu(y)$, so by \eqref{eq:regret} the score risk is the
individual regret of empirical Bayes denoising: the excess squared error
on a fresh observation over the Bayes rule that knows $\mu$.

Although Gaussian convolution makes $p_\mu$ smooth and positive for every
$\mu$, including discrete ones, the minimax rate depends strongly on the
tails of $\mu$. We determine this dependence exactly. All rates below
hold uniformly over sample sizes $n\ge1$ and mixing scales $\sigma\ge1$,
and depend on these parameters through $h\coloneqq n/\sigma^d$.

\emph{General tail constraints.} Let $\Phi$ be a growth function
satisfying Assumption~\ref{ass:phi}: $\log\Phi$ is convex on the
logarithmic scale and grows at most quadratically.
Theorem~\ref{thm:general-phi} gives the minimax rate under
$\E\Phi(\|U\|/\sigma)\le2$ and under its directional analogue.
The critical radius $r$ solves $r^d\Phi(r)=h$, balancing the volume per
observation, $(\sigma r)^d/n$, against the tail bound $1/\Phi(r)$.
The increment $B\coloneqq1+\log(\Phi(r)/\Phi(r/2))$ measures how fast $\Phi$
grows at that radius. The minimax risk is of order
$\min\{1,B^{1+d/2}/\Phi(r)\}$, with constants depending only on $d$ and
$\Phi$. Remark~\ref{rem:noise-rescaling} extends the result to any known
noise variance $0<t\le\sigma^2$. We next specialize the general tail bound
to power and exponential moment constraints; Table~\ref{tab:tail-rates}
summarizes both cases.

\emph{Power moments.} For $\Phi(u)\coloneqq1+u^p$ with $p>0$, the constraint
becomes $\E\|U\|^p\le\sigma^p$ and $B$ stays bounded.
\citet[Section~4]{PW21} asked whether the upper bound of \citet{JZ09}
on individual regret for scalar normal means under this constraint is
tight up to logarithmic factors.
In Corollary~\ref{cor:phi-moment}, we show
that the minimax individual regret is of order $\min\{1,h^{-p/(p+d)}\}$
in every dimension, also when the moment bound is imposed only in each
unit direction. For $d=1$ this answers their question: the power
$p/(p+1)$ is sharp and no logarithmic factor is needed, which closes the
gap between the upper bound and the lower bound of \citet{SW26}.

\emph{Exponential moments.} For $\Phi(u)\coloneqq e^{u^\alpha}$ with
$0<\alpha\le2$, the increment $B$ grows like $r^\alpha$ for large $r$.
Under the resulting constraint $\E\exp((\|U\|/\sigma)^\alpha)\le2$,
we show in Corollary~\ref{thm:phi-alpha} that the minimax rate is of order
\[
 \min\!\left\{1,\frac{\log^{1+d/2+d/\alpha}(e+h)}{h}\right\}.
\]
For large $h$, sub-Gaussian tails give $h^{-1}(\log h)^{1+d}$, and
passing to exponential tails costs a further factor $(\log h)^{d/2}$.
Thus the tail index enters the rate through the power of the logarithm.
For $d=1$ and sub-Gaussian tails at fixed $\sigma$, the rate removes the factor
$(\log\log n)^2$ from the best previous upper bound \citep{HM26}. For
$d\ge2$, and for $\alpha<2$ in every dimension, we are not aware of a
previous sharp rate (Section~\ref{sec:related}).

\emph{Upper bound.} The proof uses a local-to-global argument. We first
bound the contribution of a single cube to the score risk for an
arbitrary mixing law. We then use the tail constraint to sum these
bounds over a grid of cubes.

The local bound in Proposition~\ref{prop:local-cube} starts from a
weighted polynomial fit to the density on a larger concentric cube.
Since $\nabla\log p_\mu=\nabla p_\mu/p_\mu$, the score estimate needs
accurate estimates of both the density and its gradient, and a small
density error can have a large gradient if it oscillates rapidly.

The key step is a weighted interpolation inequality,
\eqref{eq:projected-interpolation}, which helps us pass from estimating
the density to estimating its gradient. It controls the first derivative
by interpolating between the zeroth and second orders. The weight is
the reciprocal of a pilot density estimate computed from half of the
sample, so errors count more where the density is small, as they do in
the score loss.

We apply the interpolation inequality to one polynomial at a time.
For the part of the error due to sampling variability, passing from the
density to its gradient introduces an extra factor in the weighted mean
squared error bound. This factor is of the same order as the inverse
squared bandwidth of the pilot estimate. We bound the bias separately
and combine the bounds for the density and its gradient to control the
score error.

For the global bound, we use a grid of cubes of side $\ell=\sqrt B$ meeting a
ball of radius proportional to $\sigma r$ centered at the origin. We
allow more terms in the polynomial near the origin, where more probability mass can
contribute to the approximation error. Section~\ref{sec:upper-shells}
sums the local risk bounds and uses the tail constraint to control the
risk of setting the estimate to zero outside the selected cubes.

\emph{Lower bound.} At one site, independent bits select Hermite
perturbations of a narrow Gaussian mixing law. Each bit has expected
posterior variance bounded away from zero. Orthogonality of the score
directions lets us combine these variances to bound the Bayes score
risk from below (Lemma~\ref{lem:local-prior}). When $\sigma r$ is large
compared with $\sqrt{\log(en)}$, we place independent copies of this
construction in a spherical shell at spacing proportional to $\sqrt B$.
We first reveal the site labels and then use the separation to bound
the cost of hiding them. Otherwise, one site at the origin suffices.

\Needspace{5\baselineskip}
\emph{Scope.} The estimator is explicit and requires $n$, $d$, $\sigma$
and $\Phi$; we do not address its numerical implementation.
Several questions remain open: whether the nonparametric maximum
likelihood estimator (NPMLE) attains the sharp rates for exponential
moments, the regime $\sigma<\sqrt t$ in which the noise dominates the
mixing scale, and adaptation to unknown $\Phi$ or $\sigma$.

\subsection{Related work}\label{sec:related}

\paragraph*{Empirical Bayes and the NPMLE}
For scalar normal means, \citet{Zhang97} and \citet{BG09} use estimates
of the marginal density $p_\mu$ and its derivative $p_\mu'$ to estimate the
posterior mean via Tweedie's formula, $y+p_\mu'(y)/p_\mu(y)$. \citet{JZ09} analyze
the NPMLE. Their Theorem~3(i), equation~(3.7), bounds the square root of
regret for a regularized Bayes rule by the Hellinger distance between
the marginal densities times a logarithmic factor, plus a regularization
term. Under additional tail and regularization conditions, part~(ii) turns
a Hellinger bound $\varepsilon$ into a regret bound of $\varepsilon^2$
up to logarithmic factors.
Under a $p$th-moment constraint at unit mixing scale and
unit noise variance, their upper bound is $n^{-p/(p+1)}$ up to a
logarithmic factor \citep[eq.~(3.8) of the extended version]{SW26}.
In Theorem~25 of the same version, \citet{SW26} prove a lower bound
of order $n^{-p/(p+1)}(\log n)^{-11}$. Corollary~\ref{cor:phi-moment}
of the present paper closes the logarithmic gap in this scalar problem.
In general dimension $d\ge1$,
\citet[Theorem~9, case~4]{SGS25} give an NPMLE upper bound of
$n^{-p/(p+d)}$ times a logarithmic factor for average in-sample denoising
regret at fixed mixing scale under heteroscedastic Gaussian noise.
\citet[Lemma~5]{PW21} show
that in the i.i.d.\ model the minimax rates for average in-sample regret
and regret on a fresh observation coincide. With common unit noise
variance, Corollary~\ref{cor:phi-moment} of the present paper gives the
sharp rate $\min\{1,h^{-p/(p+d)}\}$ for both settings, where
$h\coloneqq n/\sigma^d$, uniformly over $n\ge1$ and $\sigma\ge1$.
At fixed $\sigma$, we attain $n^{-p/(p+d)}$ with a different estimator,
without the logarithmic factor in the NPMLE bound.

For sub-Gaussian mixing laws with unit noise variance,
Corollary~\ref{thm:phi-alpha} of the present paper gives the sharp
minimax rate $\min\{1,h^{-1}\log^{d+1}(e+h)\}$ in every dimension
$d\ge1$, uniformly over $n\ge1$ and $\sigma\ge1$. At fixed $\sigma$,
this rate is of order $(\log n)^{d+1}/n$, matching the scalar lower
bound $(\log n)^2/n$ of \citet[Theorem~1 and Lemma~5]{PW21} when $d=1$.
The scalar upper bounds of
\citet[Corollary~4]{CW26} and \citet[Lemma~1 and Theorem~2 with $k=1$]{KPT26}
are of order $(\log n)^3(\log\log n)^2/n$.
\citet[Corollary~1.2(i)]{HM26} obtain an upper bound of order
$(\log n)^2(\log\log n)^2/n$ for the unconstrained NPMLE.
For scalar mixing laws supported on a fixed bounded interval of positive length,
\citet[Corollary~5]{CW26} and \citet[Theorem~2 with $k=1$]{KPT26}
obtain the faster minimax rate $n^{-1}(\log n/\log\log n)^2$.

For sub-Gaussian mixing laws at fixed scale, the squared Hellinger risk
bound of \citet[Corollary~2.2]{SG20} for mixture density estimation
exceeds the minimax lower bound of \citet[Theorem~2.2]{KG22} by a factor
of $\log n$. Under coordinatewise sub-Gaussian tails about the mean,
the unconstrained NPMLE attains the sharp rate $(\log n)^d/n$ for $d=1$
\citep[Theorem~1.1(i)]{HM26} and $d\ge2$ \citep[Corollary~1.2]{WL26}.
This rate is a factor of $\log n$ smaller than the score estimation rate.

\paragraph*{Score estimation and diffusion models}
\citet{Vin11} connected denoising autoencoders to score matching, and
score-based diffusion models estimate Gaussian-smoothed scores across
noise levels \citep{SSKKEP21}. Under Lipschitz and moment assumptions,
\citet[Theorem~2]{CCLLSZ23} bound the total variation error of their
diffusion sampler in terms of the $L^2$ score error at the time grid
points, the discretization error and the error from Gaussian
initialization. Related works analyze the efficiency of
score matching \citep{KHR23}, data on a low-dimensional linear subspace
\citep{CHZW23}, Besov densities bounded away from zero on a cube
\citep{OAS23}, and finite Gaussian mixtures \citep{SCK23,GKL25}.
Without density lower bounds, \citet{WWY24} analyze empirical Bayes
smoothing for sub-Gaussian densities with Lipschitz scores, and
\citet{ZYLL24} obtain polylogarithmic-over-$n$ score bounds at fixed
noise variance under sub-Gaussianity by adding Gaussian noise to clean
training samples. Sharp score rates across noise levels are also established
for H\"older densities on $[-1,1]$ bounded above and away from zero
\citep[Theorems~1, 6 and 7]{DKXZ24} and for densities whose ratio to the
standard Gaussian density lies in a H\"older ball of order greater than one
and is bounded away from zero \citep[Theorem~4.1]{WXLZ26}.
See also \citet{YY26} for heavy-tailed targets
from clean samples and \citet{CC25} for diffusion-based empirical Bayes
with compactly supported priors. Here, only noisy observations from
the mixture are available. In Theorem~\ref{thm:general-phi}, we prove
matching upper and lower bounds uniformly over $\sigma\ge1$
for discrete as well as continuous $\mu$.

\subsection{Organization and notation}\label{sec:organization}
Section~\ref{sec:model} defines the model, denoising regret and tail
classes. Section~\ref{sec:main-result} states the main theorem, its
corollaries for power and exponential moments, and the rescaling for
general noise variance. Sections~\ref{sec:upper} and~\ref{sec:lower}
prove the upper and lower bounds, respectively, and
Table~\ref{tab:proof-symbols} collects the notation used in the proofs.

\paragraph*{Notation}
For $x\in\R^d$, $\|x\|$ denotes the Euclidean norm and
$\langle\cdot,\cdot\rangle$ the Euclidean inner product. Write
$\mathbb B(x,r)\coloneqq\{z:\|z-x\|<r\}$ and $\overline{\mathbb B}(x,r)\coloneqq\{z:\|z-x\|\le r\}$.
For a vector field $g$, write $\|g\|_\infty\coloneqq\sup_x\|g(x)\|$.
We use $[t]_+\coloneqq\max\{t,0\}$ and $\log_+t\coloneqq[\log t]_+$. Write
$\varphi_d$ for the standard Gaussian density on $\R^d$ and
$\mu*\varphi_d$ for the density of $U+Z$. For a Gaussian kernel with
variance $t>0$ in each coordinate, write $\varphi_{d,t}$ for the density
of $N(0,tI_d)$. For a positive differentiable density $g$, $s_g\coloneqq\nabla\log g$
is its score. We write $x\lesssim y$ if $x\le Cy$ for a constant $C\in(0,\infty)$
and $x\asymp y$ if $x\lesssim y\lesssim x$; subscripts list the only
quantities on which the constants depend. The letters $C,c$ denote
positive constants whose values may change from line to line. Write
$\log^k(x)\coloneqq(\log x)^k$ and $\mathbf 1_A$ for the indicator of $A$.

\section{Observation model, regret and moment classes}\label{sec:model}

\subsection{Model, risk and regret}\label{sec:setup}
Let $U_1,\ldots,U_n$ be i.i.d.\ with law $\mu$ on $\R^d$.
We observe
\begin{equation}\label{eq:observation-model}
 Y_i\coloneqq U_i+Z_i,\qquad 1\le i\le n,
\end{equation}
where the $Z_i$ are independent standard Gaussian vectors, independent
of the $U_i$. Write $p_\mu\coloneqq\mu*\varphi_d$ for the observation
density.
A score estimator is a jointly measurable map
$(Y_1,\ldots,Y_n,y)\mapsto\widehat s(y)\in\R^d$, with the training
sample suppressed in the notation. Its risk is
\begin{equation}\label{eq:score-risk}
 R_{p_\mu}(\widehat s)
 \coloneqq \E\int\|\widehat s(y)-s_{p_\mu}(y)\|^2p_\mu(y)\,dy
 =\E\|\widehat s(Y)-s_{p_\mu}(Y)\|^2,
\end{equation}
where the test observation $Y$ is an independent copy of $Y_1$.
The first expectation averages over $(Y_1,\ldots,Y_n)$ and the second
over $(Y_1,\ldots,Y_n,Y)\sim p_\mu^{\otimes(n+1)}$.

\paragraph*{Denoising regret}
For an independent test pair $(U,Y)$ from \eqref{eq:observation-model},
Tweedie's formula \citep[eq.~(7)]{SGS25} gives
\begin{equation}\label{eq:score-noise}
 s_{p_\mu}(Y)=\E[U-Y\mid Y]=\E[-Z\mid Y].
\end{equation}
Thus the Bayes denoiser is $\mathcal D_\mu(y)\coloneqq y+s_{p_\mu}(y)$.
Given a score estimator, set $\widehat{\mathcal D}(y)\coloneqq y+\widehat s(y)$.
By orthogonality of conditional expectation and \eqref{eq:score-risk},
\begin{equation}\label{eq:regret}
 \E\|\widehat{\mathcal D}(Y)-U\|^2-\E\|\mathcal D_\mu(Y)-U\|^2
 =R_{p_\mu}(\widehat s).
\end{equation}
Since $U-Y=-Z$ is square integrable, this identity holds for every
mixing law, even without moment assumptions. Conversely, any denoiser
defines a score estimator by subtracting $y$. Thus minimax individual
denoising regret equals minimax score risk over each class of mixing laws.

\subsection{Tail constraints}\label{sec:classes}
We constrain the mixing distribution through a growth function $\Phi$,
writing $F\coloneqq\log\Phi$.

\begin{assumption}\label{ass:phi}
The function $\Phi\colon[0,\infty)\to[1,\infty)$ is continuous,
nondecreasing and unbounded, with $\Phi(0)=1$. Moreover,
\begin{equation}\label{eq:phi-convexity}
 \xi\longmapsto F(e^\xi)\ \text{is convex on }\R,
\end{equation}
and there exists a constant $C_\Phi<\infty$ such that
\begin{equation}\label{eq:phi-growth}
 F(u)\le C_\Phi(1+u^2)\quad\text{for all }u\ge0.
\end{equation}
\end{assumption}

For $\sigma>0$, define the \emph{radial} and \emph{directional} classes of
mixing distributions by
\begin{equation}\label{eq:phi-classes}
\begin{aligned}
 \mathcal P^{\mathrm{rad}}_\Phi(\sigma)
 &\coloneqq\bigl\{\mu:\ \E\,\Phi(\|U\|/\sigma)\le2\bigr\},\\
 \mathcal P^{\mathrm{dir}}_\Phi(\sigma)
 &\coloneqq\Bigl\{\mu:\ \sup_{\|\mathbf v\|=1}\E\,\Phi(|\langle \mathbf v,U\rangle|/\sigma)\le2\Bigr\},
\end{aligned}
\end{equation}
where $U\sim\mu$. For the loss in \eqref{eq:score-risk}, the corresponding minimax risks are
\begin{equation}\label{eq:minimax-risk}
 \mathcal R^\star_n(\Phi,\sigma)
 \coloneqq\inf_{\widehat s}\,\sup_{\mu\in\mathcal P^\star_\Phi(\sigma)}
   R_{p_\mu}(\widehat s),
 \qquad \star\in\{\mathrm{rad},\mathrm{dir}\},
\end{equation}
with dimension $d$ suppressed. Since $|\langle \mathbf v,U\rangle|\le\|U\|$ for
$\|\mathbf v\|=1$ and $\Phi$ is nondecreasing, \eqref{eq:phi-classes} gives
$\mathcal P^{\mathrm{rad}}_\Phi(\sigma)\subset\mathcal P^{\mathrm{dir}}_\Phi(\sigma)$
and hence, by \eqref{eq:minimax-risk},
$\mathcal R^{\mathrm{rad}}_n(\Phi,\sigma)\le\mathcal R^{\mathrm{dir}}_n(\Phi,\sigma)$.

\section{Main result}\label{sec:main-result}

\begin{theorem}[Minimax rate under a general moment bound]\label{thm:general-phi}
Let $d\ge1$ and let $\Phi$ satisfy Assumption~\ref{ass:phi}. For
$n\ge1$ and $\sigma\ge1$, put $h\coloneqq n/\sigma^d$ and define $r>0$
and $B$ by
\begin{equation}\label{eq:phi-critical}
 r^d\Phi(r)=h,\qquad B\coloneqq 1+F(r)-F(r/2).
\end{equation}
Here $r$ is unique, since $u\mapsto u^d\Phi(u)$ is continuous and
strictly increasing from $0$ to $\infty$. There exist constants $0<c\le C<\infty$, depending only on $d$ and $\Phi$,
such that for all $n,\sigma$ as above, the minimax risks in
\eqref{eq:minimax-risk} satisfy
\begin{equation}\label{eq:phi-risk}
 c\,\min\!\left\{1,\frac{B^{\,1+d/2}}{\Phi(r)}\right\}
 \le\mathcal R^{\mathrm{rad}}_n(\Phi,\sigma)
 \le\mathcal R^{\mathrm{dir}}_n(\Phi,\sigma)
 \le C\,\min\!\left\{1,\frac{B^{\,1+d/2}}{\Phi(r)}\right\}.
\end{equation}
\end{theorem}

\begin{remark}[General noise variance]\label{rem:noise-rescaling}
For known noise variance $t>0$, dividing all observations by $\sqrt t$
gives $\mathcal R^\star_{n,t}(\Phi,\sigma)=t^{-1}\mathcal R^\star_n(\Phi,\sigma/\sqrt t)$
for every $\sigma>0$, where $\mathcal R^\star_{n,t}$ is the minimax score
risk with noise covariance $tI_d$. Thus \eqref{eq:phi-risk} applies for
$\sigma\ge\sqrt t$ with $h\coloneqq n(\sqrt t/\sigma)^d$ and an overall factor
$1/t$. The Bayes denoiser adds $t$ times the score to the observation,
so the corresponding minimax regret is $t^2\mathcal R^\star_{n,t}(\Phi,\sigma)$.
\end{remark}

\begin{remark}[The halving factor in $B$]\label{rem:increment}
For any fixed $\lambda>1$, one may replace $B$ in \eqref{eq:phi-risk} by
$B_\lambda\coloneqq 1+F(r)-F(r/\lambda)$, with comparison constants depending also
on $\lambda$. For example,
\[
 B\le 1+F(r)-F(r/3)\le 1+\frac{\log 3}{\log 2}(B-1).
\]
Indeed, $F(r)-F(r/\lambda)$ is nondecreasing in $\lambda$, while
$[F(r)-F(r/\lambda)]/\log \lambda$ is nonincreasing in $\lambda$ by convexity of
$x\mapsto F(e^x)$ on $[\log r-\log \lambda,\log r]$.
\end{remark}

\begin{remark}[Interpretations of $r$ and $B$]\label{rem:radius}
We explain $r$ and $B$ through the lower-bound construction. When
$\sigma r$ is large compared with $\sqrt{\log(en)}$,
Section~\ref{sec:lower-sites} places sites on a grid in a spherical
shell. The parameter $r$ sets the radius of the shell, and $B$ determines
the spacing and weights of the sites.

\emph{The radius $r$.} To identify the radial scale, consider a
hypothetical grid with constant spacing and mass $1/n$ at each site.
For each such site $z$, the number of training draws from $z$ is
$\sum_{i=1}^n\mathbf 1_{\{U_i=z\}}\sim\operatorname{Bin}(n,1/n)$.
It is zero with probability $(1-1/n)^n\to e^{-1}$. For $u\ge1$, the shell
$\sigma u\le\|x\|\le2\sigma u$ has room for order $(\sigma u)^d$ such
sites, while the radial moment constraint \eqref{eq:phi-classes} bounds its mass
by $2/\Phi(u)$. Ignoring constants, the resulting upper bound on the
mass of these sparsely sampled sites is $\min\{(\sigma u)^d/n,1/\Phi(u)\}$.
For $h\ge\Phi(1)$ the two terms balance at $u=r\ge1$, where
$r^d\Phi(r)=h$. For $h<\Phi(1)$, \eqref{eq:phi-critical} defines $r<1$,
and \eqref{eq:phi-risk} gives risk of constant order.
The corresponding spatial radius satisfies
\begin{equation}\label{eq:R-volume}
 R\coloneqq\sigma r,\qquad \frac{R^d}{n}=\frac{1}{\Phi(r)}.
\end{equation}

\emph{The increment $B$.} Step~2 of the lower-bound proof
(Section~\ref{sec:lower-sites}) uses this radius $R$ to place the
noncentral components at lattice points between radii $R/8$ and $R/4$
(Figure~\ref{fig:lower-sites}). By \eqref{eq:shifted-site-moment} and
\eqref{eq:local-phi-moment}, each such component has radial
$\Phi$-moment at most $\Phi(r/2)+2$. With the remaining mass at zero,
the moment constraint therefore holds whenever the total noncentral mass
is at most $1/(\Phi(r/2)+1)$. The ratio of this sufficient bound to
$1/\Phi(r)$ is $\Phi(r)/(\Phi(r/2)+1)\asymp e^{B-1}$.
The construction spends part of this gain: by \eqref{eq:site-moment},
$k$ sites of weight $w=\varepsilon_{\mathrm{site}} e^{B/4}/n$ as in
\eqref{eq:sites} satisfy $kw\le1/(\Phi(r/2)+1)$ once
$\varepsilon_{\mathrm{site}}$ is small. Each site then receives about
$nw$ training observations. To keep the sites distinguishable, the
lattice spacing is $\eta=D\sqrt B$. Gaussian tails bound the
expected number of observations from one site that fall closer to
another noncentral site by $Cnw\,e^{-cD^2B}$, which is uniformly small
for a large fixed $D$. When $B$ is bounded, the weights and the spacing
have the same orders as in the radius calculation. When $B$ is large,
the shell holds fewer sites, each with more mass.

\end{remark}

\begin{table}[htbp]
\caption{Specializations of Theorem~\ref{thm:general-phi} for large
$h\coloneqq n/\sigma^d$, with $L_h\coloneqq\log(e+h)$. The last three columns give the
orders of $r$ and $B$ from \eqref{eq:phi-critical} and of the minimax risk
$\mathcal R^\star_n(\Phi,\sigma)$ in \eqref{eq:power-rate} and \eqref{eq:exponential-rate}.}
\label{tab:tail-rates}
\centering
\small
\begin{tabular*}{\linewidth}{@{\extracolsep{\fill}}lcccc@{}}
\toprule
Mixing condition & $\Phi(u)$ & $r$ & $B$ & $\mathcal R^{\star}_n$\\
\midrule
\begin{tabular}{@{}l@{}}Fixed $p$th moment ($p>0$)\\
$\E\|U\|^p\le\sigma^p$\end{tabular}
 & $1+u^p$ & $h^{1/(d+p)}$ & $1$ & $h^{-p/(p+d)}$\\[3pt]
\begin{tabular}{@{}l@{}}Exponential moment ($0<\alpha\le2$)\\
$\E\exp\bigl((\|U\|/\sigma)^\alpha\bigr)\le2$\end{tabular}
 & $e^{u^\alpha}$ & $L_h^{1/\alpha}$ & $L_h$ & $h^{-1}L_h^{1+d/2+d/\alpha}$\\
\bottomrule
\end{tabular*}
\end{table}

\begin{corollary}[Power moments]\label{cor:phi-moment}
Let $p>0$ and $\Phi(u)\coloneqq 1+u^p$, so that
$\mathcal P^{\mathrm{rad}}_\Phi(\sigma)=\{\mu:\E\|U\|^p\le\sigma^p\}$ and
$\mathcal P^{\mathrm{dir}}_\Phi(\sigma)=\{\mu:\sup_{\|\mathbf v\|=1}\E|\langle \mathbf v,U\rangle|^p\le\sigma^p\}$.
For $\star\in\{\mathrm{rad},\mathrm{dir}\}$, uniformly over $n\ge1$
and $\sigma\ge1$,
\begin{equation}\label{eq:power-rate}
 \mathcal R^\star_n(\Phi,\sigma)
 \asymp_{d,p}\min\{1,h^{-p/(p+d)}\}.
\end{equation}
\end{corollary}
\begin{proof}
To verify \eqref{eq:phi-convexity} and \eqref{eq:phi-growth}, note that $F(e^\xi)=\log(1+e^{p\xi})$
is convex and $F(u)\le\log 2+p\log(1+u)\le C_p(1+u^2)$.
The ratio $(1+r^p)/(1+(r/2)^p)$ lies in $[1,2^p]$, so $B\asymp_p 1$.
For $h\ge2$ we have $r\ge1$ and \eqref{eq:phi-critical} gives $h=r^d(1+r^p)\asymp r^{d+p}$, whence
$1/\Phi(r)\asymp h^{-p/(p+d)}$. For $h\le2$, $r\le1$ and both minima in
the comparison are bounded below by positive constants. Apply \eqref{eq:phi-risk}.
\end{proof}

\begin{corollary}[Exponential moments]\label{thm:phi-alpha}
Fix $0<\alpha\le2$ and let $\Phi(u)\coloneqq\exp(u^\alpha)$. For
$\star\in\{\mathrm{rad},\mathrm{dir}\}$, uniformly over $n\ge1$
and $\sigma\ge1$,
\begin{equation}\label{eq:exponential-rate}
 \mathcal R^\star_n(\Phi,\sigma)
 \asymp_{d,\alpha}\min\!\left\{1,
 \frac{\log^{1+d/2+d/\alpha}(e+h)}{h}\right\}.
\end{equation}
In particular, exponential tails ($\alpha=1$) give logarithmic exponent
$1+3d/2$, and sub-Gaussian tails ($\alpha=2$) give $1+d$.
\end{corollary}
\begin{proof}
Here \eqref{eq:phi-convexity} and \eqref{eq:phi-growth} hold since $F(e^\xi)=e^{\alpha\xi}$ is convex
and $u^\alpha\le1+u^2$.
For $r\ge1$, \eqref{eq:phi-critical} gives $\log h=r^\alpha+d\log r\asymp_{d,\alpha}r^\alpha$ and
$B=1+(1-2^{-\alpha})r^\alpha\asymp_\alpha r^\alpha$. Substituting
$1/\Phi(r)=r^d/h$ into \eqref{eq:phi-risk} yields the claim. For
$r\le1$, $h\le e$ and both minima are of constant order.
\end{proof}

\section{Proof of the upper bound}\label{sec:upper}
The upper bound has two parts. Proposition~\ref{prop:local-cube} below
estimates the score on a single cube, for every Gaussian location
mixture. Section~\ref{sec:upper-shells} applies it on a grid of cubes
and sums the local bounds using the tail constraint.
Sections~\ref{sec:pilot} and~\ref{sec:local-score} then prove the
proposition: the first constructs the weighted polynomial fit and
controls its random weight, and the second turns the fit into a score
estimate. Table~\ref{tab:proof-symbols} lists the main symbols used in
the two proofs.

\begin{table}[!htp]
\caption{Main symbols in the proofs, grouped by their use.}
\label{tab:proof-symbols}
\centering\small
\setlength{\extrarowheight}{2.5pt}
\begin{tabular}{@{}>{\raggedright\arraybackslash}p{.22\linewidth}
  >{\raggedright\arraybackslash}p{\dimexpr.62\linewidth-4\tabcolsep\relax}
  >{\raggedright\arraybackslash}p{.16\linewidth}@{}}
\toprule
Symbol & Meaning & Reference\\
\midrule
\multicolumn{3}{@{}l}{\emph{Both bounds}}\\
$U$, $Z$, $Y$, $p_\mu$ & $Y=U+Z$ has density $p_\mu$, with $U\sim\mu$ and independent $Z\sim N(0,I_d)$ & \eqref{eq:observation-model}\\
$h$, $r$, $F$, $B$ & $h=n/\sigma^d$, $r^d\Phi(r)=h$, $F=\log\Phi$, $B=1+F(r)-F(r/2)$ & Sec.~\ref{sec:classes}, \eqref{eq:phi-critical}\\
$R$ & spatial radius $\sigma r$, with $R^d/n=1/\Phi(r)$ & \eqref{eq:R-volume}\\[2pt]
\multicolumn{3}{@{}l}{\emph{Upper bound on the grid (Section~\ref{sec:upper-shells})}}\\
$\mathcal Q$, $\ell$, $a_Q$, $v_Q$ & cubes meeting $\overline{\mathbb B}(0,C_\rho R)$, common side $\sqrt B$, rescaled distance from $0$ to $6Q$, degree parameter & \eqref{eq:grid-params}\\[2pt]
\multicolumn{3}{@{}l}{\emph{Estimation on one cube (Sections~\ref{sec:pilot} and~\ref{sec:local-score})}}\\
$v$, $K$, $\mathcal P_K$, $N_K$ & local parameter $v=v_Q$ on the grid, degree $K\asymp_d v$, polynomial space and its dimension & \eqref{eq:grid-params}, \eqref{eq:local-degree}\\
$X$, $f$, $\theta_Q$ & rescaled observation, its density, mass $P_Y(6Q)$ & \eqref{eq:cube-coordinates}\\
$V_j$ & rescaled cube $jQ$ for $j\in\{1,2,4,6\}$ & \eqref{eq:cube-coordinates}\\
$f_0$, $f_1$, $T$ & nearby and distant contributions to $f$, score cutoff & \eqref{eq:cube-components}\\
$q$, $\omega$ & positive density estimate from the first subsample, weight $\omega=1/q$ & \eqref{eq:weight}\\
$\mathbf P$, $\Pi$ & basis of $\mathcal P_K$ orthonormal in $L^2(\omega)$, orthogonal projection onto $\mathcal P_K$ & Sec.~\ref{sec:pilot}\\
$\widehat f$, $H$ & polynomial fit and matrix bounding the conditional covariance of its coefficients by $H/n_2$ & \eqref{eq:estimated-polynomial}, \eqref{eq:coefficient-variance}\\
$\widehat t$, $\widehat s_Q$ & clipped score before and after rescaling to $Q$ & \eqref{eq:local-fit}\\
$A$, $\mathcal E$, $\mathbf G$ & diagonal matrix with entries $1-x_i^2$, weighted quadratic form, Gram matrix of $A^{1/2}\nabla P_{\boldsymbol{\alpha}}$ in $L^2(\omega)$ & \eqref{eq:cube-energy}\\[2pt]
\multicolumn{3}{@{}l}{\emph{Lower bound (Section~\ref{sec:lower})}}\\
$\tau$, $G_0$, $\mathcal C_\tau$ & mixing variance, $N(0,\tau I_d)$ and local family & Lemma~\ref{lem:local-prior}\\
$m$, $b_m$ & one-site training sample budget and Bayes risk lower bound & Lemma~\ref{lem:local-prior}, \eqref{eq:local-bayes}\\
$D$, $\eta$, $M$ & spacing multiplier, lattice spacing $\eta=D\sqrt B$ and threshold constant in $R^2>M\log(en)$ & \eqref{eq:separated-regime}\\
$z_j$, $k$ & site locations and number of noncentral sites & \eqref{eq:site-count}--\eqref{eq:sites}\\
$\varepsilon_{\mathrm{site}}$, $w$ & mass parameter and mass $w=\varepsilon_{\mathrm{site}}e^{B/4}/n$ per noncentral site & \eqref{eq:sites}, \eqref{eq:site-moment}\\
$S_i$, $S$, $p_j$ & training and test labels, observation density at site $j$ & \eqref{eq:site-densities}\\
$\bar p$, $\bar s$, $\mathcal K$ & reference density $G_0*\varphi_d$, its score, operator $\mathcal K f(y)=\E_{G_0}[f(U)\mid Y=y]$ & Sec.~\ref{sec:local-prior}\\
$K_{\mathrm H}$, $N_{\mathrm H}$ & Hermite degree scale and number of perturbation directions & \eqref{eq:hermite-count}, \eqref{eq:hermite-parameters}\\
$\phi_i$, $\boldsymbol\nu_i$, $\mathbf u$ & perturbation directions, orthonormal score directions and vector of perturbation bits & \eqref{eq:hermite-directions}, \eqref{eq:hermite-perturbation}\\
\bottomrule
\end{tabular}
\end{table}

For a cube $Q$ with center $c_Q$ and $a>0$,
write $aQ\coloneqq\{c_Q+a(y-c_Q):y\in Q\}$ for its concentric dilation. Write
$P_Y(dy)\coloneqq p_\mu(y)\,dy$ for the law of $Y\sim p_\mu$.

\Needspace{9\baselineskip}
\begin{proposition}[Local score estimation on a cube]\label{prop:local-cube}
Let $Q\subset\R^d$ be an axis-aligned cube of
side $\ell\ge1$. For every $v\ge\ell^2$ and $n\ge1$ there is a
measurable estimator $\widehat s_Q$, with
$\|\widehat s_Q\|_\infty\le C_d v/\ell$, such that for every
$p_\mu=\mu*\varphi_d$,
\begin{equation}\label{eq:cube-risk}
 \E\int_Q\|\widehat s_Q(y)-s_{p_\mu}(y)\|^2p_\mu(y)\,dy
 \le\frac{C_d}{\ell^2}\left\{\frac{v^{d+2}}n+e^{-v}P_Y(6Q)\right\}.
\end{equation}
For fixed $Q$ and $v$, $\widehat s_Q$ uses only $n$ and the indexed
data $\{(i,Y_i):1\le i\le n,\ Y_i\in4Q\}$.
\end{proposition}

The left side of \eqref{eq:cube-risk} is the contribution of $Q$ to the
risk, $\E[\mathbf 1_{\{Y\in Q\}}\|\widehat s_Q(Y)-s_{p_\mu}(Y)\|^2]$, so
these contributions add over disjoint cubes. The first term on the right
is the estimation error of a polynomial fit of degree of order $v$; the
second is an approximation error, and its factor $P_Y(6Q)$ lets us sum
it over a grid with a single moment bound.

In Section~\ref{sec:upper-shells} we take $\ell=\sqrt B$ and
$B\le v_Q\le B+F(r)$. Under the exponential moment constraint of
Corollary~\ref{thm:phi-alpha}, $v_Q\asymp\ell^2\asymp\log h$ on every
selected cube for large $h$; at fixed $\sigma$, $v_Q\asymp\log n$ and
$\ell\asymp\sqrt{\log n}$. Under the power moment constraint of
Corollary~\ref{cor:phi-moment}, $\ell\asymp1$, while $v_Q\asymp\log h$
on the cube containing the origin for large $h$.

\subsection{Localization on a single grid}\label{sec:upper-shells}

\begin{proof}[Proof of the upper bound in Theorem~\ref{thm:general-phi}]
Let $\mu\in\mathcal P^{\mathrm{dir}}_\Phi(\sigma)$. Recall $r,B$ from
\eqref{eq:phi-critical} and $R=\sigma r$ from \eqref{eq:R-volume}.
Constants in this proof may depend on $d$ and $\Phi$. By
\eqref{eq:score-noise} and conditional Jensen, the zero estimator has risk at most $d$.
If $r<1$, then $\Phi(r)\le\Phi(1)$ and $B\ge1$, so the minimum in
\eqref{eq:phi-risk} is at least $1/\Phi(1)$. If $B^{1+d/2}\ge\Phi(r)$,
the minimum equals one. In either case the zero estimator suffices.
Henceforth take $r\ge1$ and $B^{1+d/2}<\Phi(r)$.

The proof assumes Proposition~\ref{prop:local-cube} and has three
steps. Step~1 chooses the cubes and the parameter $v_Q$, which sets the
degree of each fit. Steps~2 and~3 sum the two terms of
\eqref{eq:cube-risk} over the cubes: the moment condition controls the
approximation errors, and the growth of $v_Q$ towards the origin
controls the estimation errors.

\emph{1. Choice of cubes and degrees.}
Set $C_\rho\coloneqq2\sqrt d+4\sqrt{C_\Phi}$, with $C_\Phi$ from
\eqref{eq:phi-growth}. Then $C_\rho\ge2\sqrt d$ and
$4C_\Phi/C_\rho^2<1/2$. We have
\begin{equation}\label{eq:observation-moment}
 \E\left[(1+\|Z\|^2)\Phi\left(\frac{\|Y\|}{C_\rho\sigma}\right)\right]
 \lesssim1 .
\end{equation}
Indeed, for the coordinate vectors $e_i$ we have
$\|U\|\le\sqrt d\max_i|\langle e_i,U\rangle|$. Since
$C_\rho\ge2\sqrt d$ and $\sigma\ge1$, the triangle inequality gives
\[
 \frac{\|Y\|}{C_\rho\sigma}
 \le \frac{\max_i|\langle e_i,U\rangle|}{2\sigma}+\frac{\|Z\|}{C_\rho}
 \le \max\left\{\frac{\max_i|\langle e_i,U\rangle|}{\sigma},
                 \frac{2\|Z\|}{C_\rho}\right\}.
\]
For the first term use the directional constraint in \eqref{eq:phi-classes}
along these vectors and independence of $U,Z$. For the second use
$\Phi(2\|Z\|/C_\rho)\le
\exp(C_\Phi+4C_\Phi\|Z\|^2/C_\rho^2)$.

Tile $\R^d$ by half-open cubes of side $\ell\coloneqq\sqrt B$ and let
$\mathcal Q$ consist of those meeting $\overline{\mathbb B}(0,C_\rho R)$.
For $Q\in\mathcal Q$ set
\begin{equation}\label{eq:grid-params}
 a_Q\coloneqq\frac{\operatorname{dist}(0,6Q)}{C_\rho\sigma},
 \qquad v_Q\coloneqq B+[F(r)-F(a_Q)]_+ .
\end{equation}
Here $\operatorname{dist}(0,6Q)\coloneqq\inf_{y\in6Q}\|y\|$. With
$\widehat s_Q$ from Proposition~\ref{prop:local-cube} at $v=v_Q$, set
\begin{equation}\label{eq:grid-estimator}
 \widehat s(y)\coloneqq\sum_{Q\in\mathcal Q}\mathbf 1_{\{y\in Q\}}\widehat s_Q(y).
\end{equation}
Thus $\widehat s$ vanishes outside the selected cubes. By \eqref{eq:grid-params},
$v_Q$ is nondecreasing as the distance from $0$ to $6Q$ decreases.
It sets the degree $K$ in \eqref{eq:local-degree}, allowing higher degrees
near the origin where more mass can contribute to the approximation error.
Figure~\ref{fig:upper-localization} shows the grid and the regions used by each fit.

\begin{figure}[htb]
\centering
\begin{tikzpicture}[font=\footnotesize,>=stealth]
\begin{scope}[x=.5cm,y=.5cm]
\foreach \i in {-3,...,3}{
 \foreach \j in {-3,...,3}{
 \pgfmathtruncatemacro{\hit}{(max(abs(\i)-.5,0)^2+max(abs(\j)-.5,0)^2 <= 8.41)}
 \ifnum\hit=1
  \fill[teal!11] (\i-.5,\j-.5) rectangle (\i+.5,\j+.5);
 \fi}}
\fill[teal!42] (1.5,.5) rectangle (2.5,1.5);
\foreach \s in {-3.5,-2.5,...,3.5}{
 \draw[black!40,thin] (\s,-3.5) -- (\s,3.5) (-3.5,\s) -- (3.5,\s);
}
\draw[thick] (0,0) circle[radius=2.9];
\fill (0,0) circle[radius=1.15pt];
\draw[->] (0,0) -- (-2.32,1.74) node[midway,above,sloped,fill=teal!11,inner sep=1pt] {$C_\rho R$};
\node at (2,1) {$Q$};
\draw[<->] (-.5,-3.9) -- (.5,-3.9);
\node[anchor=west] at (.65,-3.9) {$\sqrt B$};
\end{scope}
\begin{scope}[shift={(5.45,0)}]
\filldraw[fill=black!3,draw=black!55,dashed] (-1.74,-1.74) rectangle (1.74,1.74);
\filldraw[fill=teal!8,draw=teal!65!black] (-1.16,-1.16) rectangle (1.16,1.16);
\filldraw[fill=teal!20,draw=teal!65!black] (-.58,-.58) rectangle (.58,.58);
\filldraw[fill=teal!42,draw=teal!65!black] (-.29,-.29) rectangle (.29,.29);
\node at (0,0) {$Q$};
\draw[thin] (.29,0) -- (2,0) node[right] {Predict on $Q$};
\draw[thin] (.58,.47) -- (2,.47) node[right] {Fit on $2Q$};
\draw[thin] (1.16,.94) -- (2,.94) node[right] {Weight from $4Q$};
\draw[thin] (1.74,1.46) -- (2,1.46) node[right] {Mass of $6Q$};
\end{scope}
\end{tikzpicture}
\caption{Localization in two dimensions. The shaded cubes on the left
meet the ball of radius $C_\rho R$. For the cube $Q$ shown on the right,
we use $Y_i\in4Q$ with $i\le\lfloor n/2\rfloor$ to choose the weight
and $Y_i\in2Q$ with $i>\lfloor n/2\rfloor$ to estimate the polynomial coefficients.
We evaluate the score on $Q$. The mass of $6Q$ enters only the proof.}
\label{fig:upper-localization}
\end{figure}
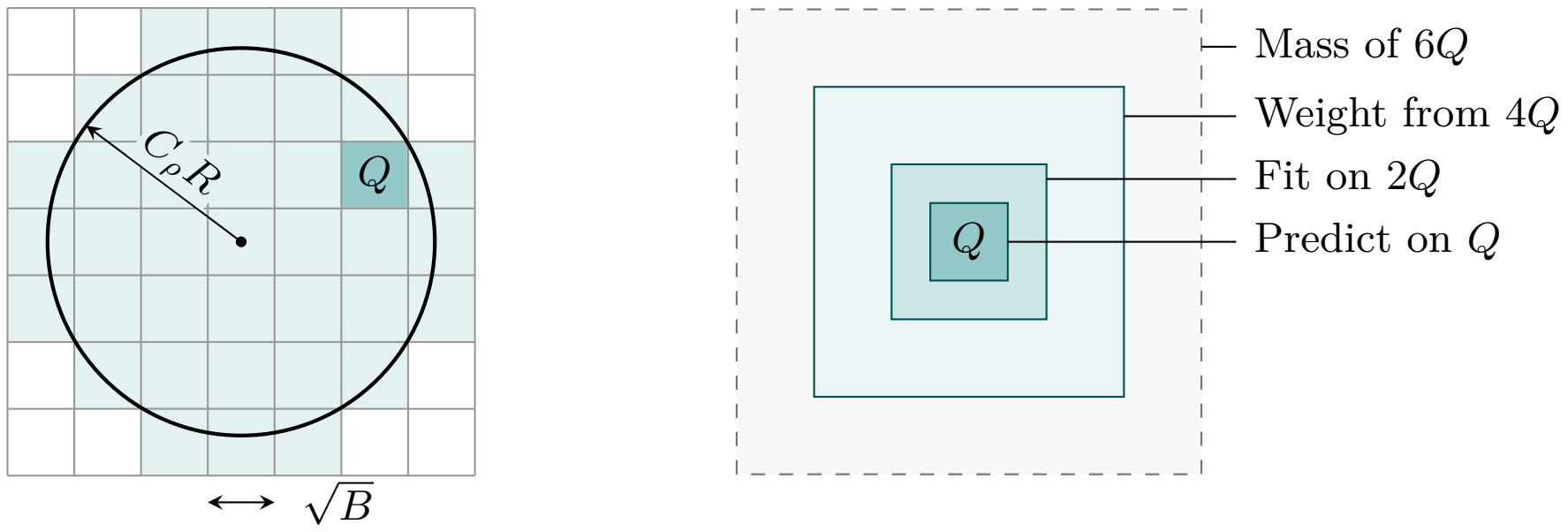

\emph{2. Summing the approximation errors.}
By \eqref{eq:grid-params}, $e^{-v_Q}\Phi(r)\le\Phi(a_Q)$.
For $y\in6Q$ we have $a_Q\le\|y\|/(C_\rho\sigma)$, and each $y$
belongs to at most $7^d$ enlarged cubes. Thus \eqref{eq:observation-moment}
gives
\begin{equation}\label{eq:grid-mass}
 \sum_{Q\in\mathcal Q} e^{-v_Q}P_Y(6Q)
 \le \frac{7^d}{\Phi(r)}\,\E\Phi\left(\frac{\|Y\|}{C_\rho\sigma}\right)
 \lesssim\frac1{\Phi(r)}.
\end{equation}
Outside the selected cubes the risk is at most
\begin{equation}\label{eq:exterior-risk}
 \E\big[\|s_{p_\mu}(Y)\|^2\mathbf 1_{\{\|Y\|>C_\rho R\}}\big]
 \le \E\big[\|Z\|^2\mathbf 1_{\{\|Y\|>C_\rho R\}}\big]
 \lesssim1/\Phi(r)
\end{equation}
by \eqref{eq:score-noise}, conditional Jensen and \eqref{eq:observation-moment}.

\emph{3. Summing the estimation errors.}
For $u\ge r/2$ we have
$[F(r)-F(u)]_+\le B-1$. For $0<u<r/2$, convexity in
\eqref{eq:phi-convexity} implies that the secant slope with right endpoint
$\log r$ is nondecreasing in the left endpoint. Thus
\[
 \frac{F(r)-F(u)}{\log(r/u)}
 \le \frac{F(r)-F(r/2)}{\log 2}=\frac{B-1}{\log 2}.
\]
Combining the two cases gives
\begin{equation}\label{eq:halving}
 [F(r)-F(u)]_+\le (B-1)\max\left\{1,\frac{\log_+(r/u)}{\log 2}\right\},
 \qquad u>0 .
\end{equation}
For $y\in Q$, the triangle inequality gives
$\|y\|\le\operatorname{dist}(0,6Q)+4\sqrt d\,\ell$. Since
$C_\rho\ge2\sqrt d$ and $\sigma\ge1$,
\[
 \frac{\|y\|}{2C_\rho\sigma}\le
 \max\left\{a_Q,\frac{4\sqrt d\,\ell}{C_\rho\sigma}\right\}
 \le \max\{a_Q,2\ell\}.
\]
By \eqref{eq:phi-growth}, $F(2\ell)\le C_\Phi(1+4\ell^2)\le 5C_\Phi B$
since $\ell^2=B\ge1$. Monotonicity and nonnegativity of $F$ now give
$F(\|y\|/(2C_\rho\sigma))\le F(a_Q)+5C_\Phi B$.
Applying \eqref{eq:halving} at $u=\|y\|/(2C_\rho\sigma)$ yields
\begin{equation}\label{eq:grid-envelope}
 v_Q\lesssim B\left(1+\log_+\frac{2C_\rho R}{\|y\|}\right),
 \qquad y\in Q,\quad y\ne0 .
\end{equation}
All selected cubes lie in a ball of radius $C R$, since
$B\le1+F(r)\lesssim r^2\le R^2$ for $r\ge1$. Integrating
\eqref{eq:grid-envelope} to the power $d+2$ over these disjoint cubes
and changing variables $y=Rz$ yields
\[
 \ell^d\sum_{Q\in\mathcal Q} v_Q^{d+2}
 \lesssim B^{d+2}R^d
 \int_{\|z\|\le C}\left(1+\log_+\frac{2C_\rho}{\|z\|}\right)^{d+2}dz
 \lesssim B^{d+2}R^d .
\]
The last integral is finite since $\int_0^1 t^{d-1}|\log t|^{d+2}dt<\infty$.
Dividing by $n\ell^{d+2}$ and using $\ell=\sqrt B$ and \eqref{eq:R-volume} gives
\begin{equation}\label{eq:grid-estimation}
 \sum_{Q\in\mathcal Q}\frac{v_Q^{d+2}}{n\ell^2}
 \lesssim\frac{R^d B^{d+2}}{n\ell^{d+2}}
 =\frac{B^{1+d/2}}{\Phi(r)}.
\end{equation}
For the estimator \eqref{eq:grid-estimator}, sum \eqref{eq:cube-risk}
over $Q\in\mathcal Q$. The estimation terms are bounded by
\eqref{eq:grid-estimation} and the approximation terms by
\eqref{eq:grid-mass} times $C_d/\ell^2$. Adding the exterior risk
\eqref{eq:exterior-risk} gives the upper bound in \eqref{eq:phi-risk}
since $\ell^2=B\ge1$. Different fits may share observations; this does
not matter because the risk is a sum over the disjoint cubes.
\end{proof}

\subsection{Density estimation on a cube}\label{sec:pilot}\label{sec:cube-density}
We fit a polynomial to the observation density on $2Q$ and estimate
its logarithmic gradient on $Q$. For $n\ge4$, put
$n_1\coloneqq\lfloor n/2\rfloor$ and $n_2\coloneqq n-n_1$. The sample is
split by index before it is restricted to any cube. The observations in
$4Q$ from the first subsample $(Y_1,\ldots,Y_{n_1})$ determine a weight
$\omega\coloneqq1/q$, and the observations in $2Q$ from the second
subsample $(Y_{n_1+1},\ldots,Y_n)$ estimate the polynomial coefficients.
Dividing by $n_2$ estimates the restriction of $p_\mu$ to $2Q$ without
knowledge of $P_Y(2Q)$. Lemma~\ref{lem:local-pilot} controls the
resulting coefficient covariance and the mass of the region where $q$ is
large compared with the nearby contribution $f_0$ defined below.
Here and in Section~\ref{sec:local-score}, implicit constants depend only on $d$.

This section has two parts. The first approximates the density on $2Q$
by a polynomial, after removing the contribution of distant mixing
points. The second constructs the estimator and states
Lemma~\ref{lem:local-pilot}.

\emph{Local approximation.}
Fix a cube $Q$ of center $c_Q$ and side $\ell\ge1$, and let $v\ge\ell^2$.
Take $n\ge4$ observations from $p_\mu$.
Write $X\coloneqq(Y-c_Q)/\ell$ and $X_i\coloneqq(Y_i-c_Q)/\ell$. Let $f$ be the
density of $X$ and $V_j$ the image of $jQ$ under this rescaling, up to
null boundaries. Then
\begin{equation}\label{eq:cube-coordinates}
 \begin{gathered}
 f(x)\coloneqq\ell^d p_\mu(c_Q+\ell x),\qquad
 s_{p_\mu}(c_Q+\ell x)=\ell^{-1}s_f(x),\\
 V_j\coloneqq[-j/2,j/2]^d\quad(j\in\{1,2,4,6\}),\qquad
 \theta_Q\coloneqq\int_{V_6}f=P_Y(6Q).
 \end{gathered}
\end{equation}

For $\vartheta\in\R^d$, put $a_\vartheta\coloneqq\ell(\vartheta-c_Q)$. The density of $X$ given $U=\vartheta$ is
\begin{equation}\label{eq:rescaled-kernel}
 k_\vartheta(x)\coloneqq\ell^d\varphi_d(c_Q+\ell x-\vartheta)
       =k_\vartheta(0)\exp(t_\vartheta(x)),\qquad
 t_\vartheta(x)\coloneqq\langle a_\vartheta,x\rangle-\ell^2\|x\|^2/2 .
\end{equation}
Set $\Lambda_d\coloneqq20+4\sqrt d$ and $T\coloneqq(\Lambda_d+2\sqrt d)v$. Split $f$ into the
contributions from nearby and distant mixing points,
\begin{equation}\label{eq:cube-components}
 f_0(x)\coloneqq\int_{\ell\|\vartheta-c_Q\|\le \Lambda_d v}k_\vartheta(x)\,\mu(d\vartheta),\qquad
 f_1(x)\coloneqq\int_{\ell\|\vartheta-c_Q\|>\Lambda_d v}k_\vartheta(x)\,\mu(d\vartheta).
\end{equation}
These are unnormalized contributions, with
$\int_{\R^d}f_0=\mu(\overline{\mathbb B}(c_Q,\Lambda_d v/\ell))$ and
$\int_{\R^d}f_1=1-\int_{\R^d}f_0$.
For either component $g$ write $s_g\coloneqq\nabla g/g$ if $g>0$ and set
$s_g\coloneqq0$ if $g\equiv0$.

For a distant point, $\|a_\vartheta\|>\Lambda_d v$. Translating $x\in V_4$ by the unit
vector $\mathbf e_\vartheta\coloneqq a_\vartheta/\|a_\vartheta\|$ moves $x$ towards the center of this Gaussian
and keeps $x+\mathbf e_\vartheta$ in $V_6$. We have
\[
 \log\frac{k_\vartheta(x+\mathbf e_\vartheta)}{k_\vartheta(x)}
 =\|a_\vartheta\|-\ell^2(\langle x,\mathbf e_\vartheta\rangle+1/2)
 \ge\|a_\vartheta\|-(2\sqrt d+1/2)v .
\]
Since $\|s_{k_\vartheta}(x)\|\le\|a_\vartheta\|+2\sqrt d\,v$, we obtain
\[
 (1+\|s_{k_\vartheta}(x)\|^2) k_\vartheta(x)
 \lesssim e^{-\|a_\vartheta\|/2+(2\sqrt d+1/2)v} k_\vartheta(x+\mathbf e_\vartheta)
 \le e^{-8v} k_\vartheta(x+\mathbf e_\vartheta).
\]
Integrate first over $x\in V_4$, using $V_4+\mathbf e_\vartheta\subset V_6$
for each $\vartheta$, then over distant $\vartheta$. Cauchy--Schwarz applied to
$\nabla f_1=\int_{\|a_\vartheta\|>\Lambda_d v}s_{k_\vartheta}k_\vartheta\,\mu(d\vartheta)$ gives
\begin{equation}\label{eq:distant-cube}
 \int_{V_4}\big(1+\|s_{f_1}\|^2\big)f_1\lesssim e^{-8v}\theta_Q .
\end{equation}

For a nearby point, \eqref{eq:rescaled-kernel} gives $\|\nabla t_\vartheta\|\le T$
on $V_4$. Integrating over nearby points in \eqref{eq:cube-components} yields
\begin{equation}\label{eq:nearby-score}
 \|\nabla f_0\|\le T f_0,\qquad \|s_{f_0}\|\le T\qquad\text{on }V_4.
\end{equation}
On $V_2$ both $|t_\vartheta|$ and
$\|\nabla t_\vartheta\|$ are at most $C_0v$, where we can take
$C_0\coloneqq(1+\sqrt d)(\Lambda_d+2\sqrt d)$. Write $\mathcal P_K$ for the space
of polynomials of total degree at most $K$. With
\begin{equation}\label{eq:local-degree}
 K\coloneqq2\lceil 8e C_0v\rceil,\qquad N_K\coloneqq\dim\mathcal P_K
 =\binom{K+d}{d}\lesssim v^d,
\end{equation}
there is a polynomial $f_*\in\mathcal P_K$ such that
\begin{equation}\label{eq:pilot-approximation}
 |f_*-f_0|+\|\nabla(f_*-f_0)\|\le e^{-5v} f_0\qquad\text{on }V_2 .
\end{equation}
Put $K_0\coloneqq K/2$. In \eqref{eq:rescaled-kernel}, replace $\exp(t_\vartheta)$ by $\sum_{j=0}^{K_0} t_\vartheta^j/j!$
and integrate against $k_\vartheta(0)\,\mu(d\vartheta)$ over nearby points.
The Taylor remainder and its gradient, divided by $\exp(t_\vartheta)$, have
sum of norms bounded by
\[
 e^{2C_0v}\left\{\frac{(C_0v)^{K_0+1}}{(K_0+1)!}
                 +C_0v\frac{(C_0v)^{K_0}}{K_0!}\right\}
 \le e^{-5v}
\]
by $K_0!\ge(K_0/e)^{K_0}$ and \eqref{eq:local-degree}. This proves
\eqref{eq:pilot-approximation} since $t_\vartheta$ has degree at most two.

\emph{Construction of the estimator.}
The decomposition \eqref{eq:cube-components} and the polynomial $f_*$
serve only in the analysis. In the rescaled coordinates the two
independent subsamples described at the start of this section are
\begin{equation}\label{eq:rescaled-subsamples}
 \mathbf X_1\coloneqq(X_1,\ldots,X_{n_1}),\quad
 \mathbf X_2\coloneqq(X_{n_1+1},\ldots,X_n),\quad
 n_1\coloneqq\lfloor n/2\rfloor,\quad n_2\coloneqq n-n_1.
\end{equation}
Using the first subsample $\mathbf X_1$, define for $x\in V_2$
\begin{equation}\label{eq:weight}
 \begin{aligned}
 \kappa(z)&\coloneqq\exp\big[-(\Lambda_d+2\sqrt d+1)\sqrt{1+\|z\|^2}\big],\\
 q(x)&\coloneqq\frac{v^d}{n_1}\left(1+\sum_{i=1}^{n_1}
    \mathbf 1_{\{X_i\in V_4\}}\kappa(v(x-X_i))\right),
 \qquad \omega(x)\coloneqq\frac1{q(x)} .
 \end{aligned}
\end{equation}
Here $q$ need not integrate to one. The added one keeps $q$ positive
and controls the effect of replacing two observations. With bandwidth
$1/v$, differentiation of \eqref{eq:weight} gives
\begin{equation}\label{eq:weight-gradient}
 \|\nabla\log q\|_\infty\le (\Lambda_d+2\sqrt d+1)v .
\end{equation}

Write $\langle g,h\rangle_\omega\coloneqq\int_{V_2} gh\,\omega$ and let
$\|\cdot\|_\omega$ be the induced norm. For $\boldsymbol{\alpha}\in\mathbb Z_{\ge0}^d$
write $|\boldsymbol{\alpha}|\coloneqq\sum_j\alpha_j$ and $x^{\boldsymbol{\alpha}}\coloneqq\prod_j x_j^{\alpha_j}$.
Apply Gram--Schmidt to the monomials $x^{\boldsymbol{\alpha}}$, $|\boldsymbol{\alpha}|\le K$, in
order of increasing degree, breaking ties lexicographically. Write $\mathbf P$
for the column of resulting orthonormal polynomials $P_{\boldsymbol{\alpha}}$. The
orthogonal projection onto $\mathcal P_K$ in $L^2(\omega)$ is
$\Pi g\coloneqq\sum_{|\boldsymbol{\alpha}|\le K}\langle g,P_{\boldsymbol{\alpha}}\rangle_\omega P_{\boldsymbol{\alpha}}$.
Using the second subsample $\mathbf X_2$, set
\begin{equation}\label{eq:estimated-polynomial}
 \widehat a\coloneqq\frac1{n_2}
    \sum_{\substack{n_1<i\le n\\ X_i\in V_2}}\frac{\mathbf P(X_i)}{q(X_i)},
 \qquad \widehat f(x)\coloneqq \mathbf P(x)^{\mathsf T}\widehat a.
\end{equation}
The moments of $\omega$ on $V_2$ are measurable functions of $\mathbf X_1$
and the monomial Gram matrix is positive definite since $\omega>0$.
Thus the basis and the estimator are jointly measurable.

Write $\|\mathbf M\|_{\mathrm{HS}}^2\coloneqq\sum_{i,j}\mathbf M_{ij}^2$ for a real matrix $\mathbf M$.
By the split in \eqref{eq:rescaled-subsamples}, conditional on $\mathbf X_1$
the observations in $\mathbf X_2$ are independent with density $f$.
Thus \eqref{eq:estimated-polynomial} gives
\begin{equation}\label{eq:coefficient-variance}
 \E[\widehat f\mid\mathbf X_1]=\Pi f,\qquad
 \Cov(\widehat a\mid\mathbf X_1)\preceq H/n_2,\qquad
 H\coloneqq\int_{V_2} \mathbf P\mathbf P^{\mathsf T}\frac{f}{q^2}.
\end{equation}

\begin{lemma}[Bounds for the random weight]\label{lem:local-pilot}
For $q$ in \eqref{eq:weight} and $H$ in \eqref{eq:coefficient-variance},
\begin{equation}\label{eq:pilot-risk}
 \E\|H\|_{\mathrm{HS}}^2\lesssim N_K,\qquad
 \E[1/q(x)]\lesssim1/f(x)\quad(x\in V_2).
\end{equation}
For a sufficiently large constant $C$ depending only on $d$,
\begin{equation}\label{eq:large-weight}
 \E\int_{\mathcal B} f_0\lesssim v^d/n+e^{-8v}\theta_Q,\qquad
 \mathcal B\coloneqq\{x\in V_1:q(x)>C f_0(x)\}.
\end{equation}
\end{lemma}

\begin{proof}
\emph{1. Controlling the reciprocal of $q$.}
For $x\in V_2$ define
\begin{equation}\label{eq:leverage}
 b(x)\coloneqq\frac{\|\mathbf P(x)\|^2}{q(x)}
 =\sup_{0\ne g\in\mathcal P_K}\frac{|g(x)|^2}{q(x)\|g\|_\omega^2}.
\end{equation}
The equality follows by expanding $g$ in the orthonormal basis.
Orthonormality and Bessel's inequality applied to each $P_{\boldsymbol{\beta}} f/q$
in $L^2(\omega)$ give, respectively,
\begin{equation}\label{eq:leverage-integrals}
 \int_{V_2} b=N_K,\qquad
 \|H\|_{\mathrm{HS}}^2\le\int_{V_2} b(f/q)^2 .
\end{equation}
Both $b$ and $q$ depend on $\mathbf X_1$. We use the following
pointwise bound for $b_*=b(x)$ and also for $b_*=1$,
\begin{equation}\label{eq:pilot-replacement}
 \E\left[b_*\left(\frac{f(x)}{q(x)}\right)^2\right]\lesssim\E b_* .
\end{equation}

Fix $x\in V_2$. For the ball $\mathbb B(x,1/v)\subset V_4$, put
$N_x\coloneqq\sum_{i=1}^{n_1}\mathbf 1_{\{X_i\in \mathbb B(x,1/v)\}}$ and
$\pi_x\coloneqq\Prob(X\in \mathbb B(x,1/v))$.
Pairing opposite shifts of each Gaussian kernel gives
$f(x+z)+f(x-z)\ge2e^{-\ell^2\|z\|^2/2}f(x)$.
Integrating over $\|z\|\le 1/v$ gives $\pi_x\gtrsim v^{-d} f(x)$ since
$\ell^2/v^2\le1$. As $\kappa$ is bounded below on the unit ball,
\eqref{eq:weight} gives
\begin{equation}\label{eq:weight-count}
 \frac{f(x)}{q(x)}\lesssim\frac{n_1\pi_x}{1+N_x}.
\end{equation}

Draw $(X'_1,X'_2)\sim f^{\otimes 2}$ independently of $\mathbf X_1$
and put $X'_i\coloneqq X_i$ for $3\le i\le n_1$. Compute $q',b_*',N_x'$ from
$\mathbf X'_1\coloneqq(X'_1,\ldots,X'_{n_1})$. For
$\mathcal J_x\coloneqq\{X'_1,X'_2\in\mathbb B(x,1/v)\}$ we have
$\Prob(\mathcal J_x\mid\mathbf X_1)=\pi_x^2$.
Since $0\le\kappa\le1$, the added one in \eqref{eq:weight} gives
$1/3\le q'/q\le3$ on $V_2$, so \eqref{eq:leverage} gives $b_*\le9b_*'$.
On $\mathcal J_x$, $2\le N_x'\le N_x+2$, so $N_x'(N_x'-1)\le2(1+N_x)^2$. Therefore
\begin{equation}\label{eq:replacement-count}
 \pi_x^2\E\frac{b_*}{(1+N_x)^2}
 =\E\frac{\mathbf 1_{\mathcal J_x} b_*}{(1+N_x)^2}
 \le18\E\frac{\mathbf 1_{\mathcal J_x} b_*'}{N_x'(N_x'-1)}
 \le\frac{18\E b_*}{n_1(n_1-1)} ,
\end{equation}
where the third fraction is zero for $N_x'<2$. For the last inequality,
average over permutations of $\mathbf X'_1$. This leaves $b_*'$ and $N_x'$
unchanged and replaces $\mathbf 1_{\mathcal J_x}$ by
$N_x'(N_x'-1)/(n_1(n_1-1))$. Now use $\E b_*'=\E b_*$.
Combining \eqref{eq:weight-count} and \eqref{eq:replacement-count} proves
\eqref{eq:pilot-replacement} since $n_1\ge2$.

Integrating \eqref{eq:pilot-replacement} for $b_*=b(x)$ and using
\eqref{eq:leverage-integrals} gives the bound on $\E\|H\|_{\mathrm{HS}}^2$.
Taking $b_*=1$ and applying
Cauchy--Schwarz proves the second bound in \eqref{eq:pilot-risk}.

\emph{2. Where $q$ is large compared with $f_0$.}
Put $\gamma\coloneqq v^d/n_1$. By \eqref{eq:distant-cube} and integrability of $\kappa$,
the contribution of distant points satisfies
\begin{equation}\label{eq:distant-weight}
 b_{\mathrm{far}}(x)\coloneqq v^d\int_{V_4}\kappa(v(x-y))f_1(y)\,dy,\qquad
 \int_{V_1} b_{\mathrm{far}}\lesssim e^{-8v}\theta_Q .
\end{equation}
By \eqref{eq:nearby-score}, $f_0(y)\le f_0(x)e^{T\|x-y\|}$ on $V_4$.
Since $\kappa^2\le\kappa$ and $\kappa(z)e^{T\|z\|/v}\le e^{-\|z\|}$,
\eqref{eq:weight} gives, for $x\in V_1$ and some $C_1$ depending only on $d$,
\[
 \E q(x)\le \gamma+C_1 f_0(x)+b_{\mathrm{far}}(x),\qquad
 \operatorname{Var}q(x)\le \gamma\{C_1 f_0(x)+b_{\mathrm{far}}(x)\}.
\]
Take $C\coloneqq2(C_1+1)$. If $f_0(x)\ge\gamma+b_{\mathrm{far}}(x)$, then
$\E q(x)\le C f_0(x)/2$ and $\operatorname{Var}q(x)\lesssim\gamma f_0(x)$.
Hence $f_0(x)\Prob(x\in\mathcal B)\lesssim\gamma$ by Chebyshev's inequality.
Otherwise the product is at most $\gamma+b_{\mathrm{far}}(x)$. Integration over $V_1$
and \eqref{eq:distant-weight} give \eqref{eq:large-weight}.
\end{proof}

\subsection{Proof of the local score bound}\label{sec:local-score}

\begin{proof}[Proof of Proposition~\ref{prop:local-cube}]
We use weighted interpolation to transfer density estimation accuracy
on $2Q$ to score estimation accuracy on $Q$. Step~1 defines the score
estimator. In Step~2 we apply \eqref{eq:projected-interpolation} to each
basis polynomial and bound the Gram matrix of the basis gradients
uniformly in the first subsample. Step~3 pairs this matrix with the
coefficient covariance, controlled in expectation by
Lemma~\ref{lem:local-pilot}, to bound the weighted errors of the density
fit and its gradient.
Step~4 converts these two errors into a bound on the score risk.

\emph{1. Construction of the score estimator.}
In the coordinates of \eqref{eq:cube-coordinates}, recall that
$\theta_Q=P_Y(6Q)$. For $n<4$ take the zero estimator, since
\eqref{eq:score-noise} and \eqref{eq:cube-coordinates} give
$\int\|s_f\|^2f\le d\ell^2\le dv$. For $n\ge4$, let $\widehat f$
be the polynomial in \eqref{eq:estimated-polynomial} and recall
$T=(\Lambda_d+2\sqrt d)v$.
The score estimator on $Q$ is
\begin{equation}\label{eq:local-fit}
 \widehat s_Q(y)\coloneqq\ell^{-1}\widehat t((y-c_Q)/\ell),\qquad
 \widehat t(x)\coloneqq
 \begin{cases}
 \Proj_{\overline{\mathbb B}(0,T)}(\nabla\widehat f(x)/\widehat f(x)),
      &\widehat f(x)>0,\\
 0,&\widehat f(x)\le0 .
 \end{cases}
\end{equation}
Here $\Proj_{\overline{\mathbb B}(0,T)}(z)\coloneqq z/\max\{1,\|z\|/T\}$ clips the
Euclidean norm at $T$. Extend $\widehat s_Q$ by zero off $Q$.
Then $\|\widehat s_Q\|_\infty\le T/\ell$. The estimator is measurable
and uses only $n$ and the indexed observations in $4Q$.

\emph{2. A weighted interpolation inequality.}
Fix the first subsample and recall the positive kernel estimate $q$ of
the local density $f$ in \eqref{eq:weight}. The weight $\omega=1/q$
means that we integrate squared errors against $dx/q(x)$, so a given
error counts more where $q$ is small. This choice reflects the score
loss. Dividing a gradient error by $f$, squaring and integrating against
$f\,dx$ leaves the factor $1/f$. Step~4 makes this comparison precise
in \eqref{eq:comparable-density-loss}.

We fit on $V_2=[-1,1]^d$ and need the gradient only on
$V_1=[-1/2,1/2]^d$. Set
\begin{equation}\label{eq:cube-energy}
 \begin{aligned}
 A(x)&\coloneqq\operatorname{diag}(1-x_1^2,\ldots,1-x_d^2),\\
 \mathcal E(g)&\coloneqq\int_{V_2}\big[(\nabla g)^{\mathsf T}A\nabla g+v^2g^2\big]\omega,\qquad
 \mathbf G_{\boldsymbol{\alpha}\boldsymbol{\beta}}\coloneqq\int_{V_2}(\nabla P_{\boldsymbol{\alpha}})^{\mathsf T}A\nabla P_{\boldsymbol{\beta}}\,\omega .
 \end{aligned}
\end{equation}
On $V_1$ we have $A\succeq(3/4)I_d$. On the boundary of $V_2$, the
$i$th diagonal entry vanishes on both faces perpendicular to $e_i$.
Thus integration by parts with the Legendre operator
$\mathcal L_A\coloneqq-\nabla\cdot(A\nabla)$ has no boundary term.
Since $\nabla\omega=-\omega\nabla\log q$, we obtain
\begin{equation}\label{eq:legendre-parts}
 \mathbf G_{\boldsymbol{\alpha}\boldsymbol{\beta}}=\langle P_{\boldsymbol{\alpha}},\mathcal L_A P_{\boldsymbol{\beta}}\rangle_\omega+W_{\boldsymbol{\alpha}\boldsymbol{\beta}},
 \qquad W_{\boldsymbol{\alpha}\boldsymbol{\beta}}\coloneqq
 \langle P_{\boldsymbol{\alpha}},(\nabla\log q)^{\mathsf T}A\nabla P_{\boldsymbol{\beta}}\rangle_\omega .
\end{equation}
For the diagonal entries we use the \emph{projected interpolation
inequality} \eqref{eq:projected-interpolation} below.
Let $\mathcal S$ be a closed subspace of $L^2(\omega)$ and
$\Pi_{\mathcal S}$ the orthogonal projection onto $\mathcal S$.
If $g\in\mathcal S$, then
$\langle g,h\rangle_\omega=\langle g,\Pi_{\mathcal S} h\rangle_\omega$ for every
$h\in L^2(\omega)$. Thus, for $g\in\mathcal S$ twice continuously differentiable
up to the boundary of $V_2$, integration by parts gives
\begin{equation}\label{eq:projected-interpolation}
 \begin{aligned}
 \|A^{1/2}\nabla g\|_\omega^2
 &=\big\langle g,\Pi_{\mathcal S}[-\omega^{-1}\nabla\cdot(\omega A\nabla g)]\big\rangle_\omega\\
 &\le \|g\|_\omega\,\big\|\Pi_{\mathcal S}[-\omega^{-1}\nabla\cdot(\omega A\nabla g)]\big\|_\omega\\
 &\le \|g\|_\omega\|\Pi_{\mathcal S}\mathcal L_A g\|_\omega
   +\|\nabla\log q\|_\infty\|g\|_\omega\|A^{1/2}\nabla g\|_\omega .
 \end{aligned}
\end{equation}
The first inequality is Cauchy--Schwarz. It bounds the weighted gradient
norm (order one) by the geometric mean of the norm of $g$ (order zero)
and the norm of its projected image under the weighted Legendre operator
(order two). For the second inequality, expand the weighted operator as
$\mathcal L_A g+(\nabla\log q)^{\mathsf T}A\nabla g$ and use the
contractivity of $\Pi_{\mathcal S}$. Since $0\preceq A\preceq I_d$ on
$V_2$, we have $\|A\nabla g\|\le\|A^{1/2}\nabla g\|$.

To see how this helps estimate the score, let $g=\widehat f-f_0$ be the
error relative to the nearby contribution $f_0$ in \eqref{eq:cube-components}.
Where $\widehat f$ and $f_0$ are positive, the score error before clipping is
\[
 \nabla\log\widehat f-s_{f_0}
 =\frac{\nabla g-g\,s_{f_0}}{\widehat f}.
\]
Thus Step~4 needs bounds on both $g$ and $\nabla g$. Applying
\eqref{eq:projected-interpolation} directly to $g$ would still require
a bound on the second-order term $\|\Pi_{\mathcal S}\mathcal L_A g\|_\omega$.

We apply \eqref{eq:projected-interpolation} to one basis polynomial at
a time because we can then evaluate this term exactly. For each
polynomial we choose $\mathcal S$ to retain that polynomial while projecting
out all preceding terms in its image under $\mathcal L_A$. Even the
centered part $\widehat f-\Pi f$ of $g$ can have nonzero coefficients
on those earlier polynomials and hence need not belong to this $\mathcal S$.
Step~3 combines the resulting bounds on $\mathbf G$ with the coefficient
covariance to control the centered error and its gradient in
\eqref{eq:polynomial-variance}. It bounds the bias $\Pi f-f_0$ and its
gradient separately in \eqref{eq:polynomial-bias}.

Fix a basis polynomial $P\coloneqq P_{\boldsymbol{\alpha}}$,
normalized by $\|P\|_\omega^2=\int_{V_2}P^2\,dx/q=1$.
The diagonal entry measures the size of its gradient,
\[
 \mathbf G_{\boldsymbol{\alpha}\boldsymbol{\alpha}}
 =\|A^{1/2}\nabla P\|_\omega^2
 =\int_{V_2}\sum_{i=1}^d(1-x_i^2)|\partial_i P(x)|^2\,\frac{dx}{q(x)} .
\]
Choose $\mathcal S$ to be the orthogonal complement in $L^2(\omega)$ of the
span of the basis polynomials preceding $P$ in the Gram--Schmidt order.
Then $P\in\mathcal S$. To compute $\Pi_{\mathcal S}\mathcal L_A P$, observe that
$\mathcal L_A x^{\boldsymbol{\beta}}-\lambda_{\boldsymbol{\beta}}x^{\boldsymbol{\beta}}$
has degree less than $|\boldsymbol{\beta}|$, where
$\lambda_{\boldsymbol{\beta}}\coloneqq\sum_{i=1}^d\beta_i(\beta_i+1)\le K(K+1)$.
For any positive weight $\omega$, Gram--Schmidt in the prescribed
monomial order gives a triangular change of basis. Hence the matrix of
$\mathcal L_A$ remains upper triangular with the same diagonal, and
\[
 \mathcal L_A P-\lambda_{\boldsymbol{\alpha}}P\in\mathcal S^\perp,
 \qquad
 \Pi_{\mathcal S}\mathcal L_A P=\lambda_{\boldsymbol{\alpha}}P .
\]
Thus the Legendre term in the last line of \eqref{eq:projected-interpolation}
is exact for $g=P$. It equals $\langle P,\mathcal L_A P\rangle_\omega
=\lambda_{\boldsymbol{\alpha}}$, independently of $\omega$.
In \eqref{eq:legendre-parts} this gives
$\mathbf G_{\boldsymbol{\alpha}\boldsymbol{\alpha}}
=\lambda_{\boldsymbol{\alpha}}+W_{\boldsymbol{\alpha}\boldsymbol{\alpha}}$.
Applying \eqref{eq:projected-interpolation} with $g=P$ and using
$\|\nabla\log q\|_\infty\le C_d v$ from \eqref{eq:weight-gradient} gives
\begin{equation}\label{eq:diagonal-interpolation}
 \begin{aligned}
 \|A^{1/2}\nabla P\|_\omega^2
 &\le \lambda_{\boldsymbol{\alpha}}\|P\|_\omega^2
    +\|\nabla\log q\|_\infty\|P\|_\omega\|A^{1/2}\nabla P\|_\omega\\
 &\le K(K+1)+C_d v\|A^{1/2}\nabla P\|_\omega .
 \end{aligned}
\end{equation}
The gradient norm appears only linearly on the right. Applying Young's
inequality to absorb half its square into the left side of \eqref{eq:diagonal-interpolation}
and using $K\asymp_d v$ from \eqref{eq:local-degree}, we obtain
\[
 \frac34\int_{V_1}\|\nabla P(x)\|^2\,\frac{dx}{q(x)}
 \le \mathbf G_{\boldsymbol{\alpha}\boldsymbol{\alpha}}
 \lesssim K^2+v^2\lesssim v^2 .
\]
This bound is uniform in the first subsample because it uses only the
bound on $\nabla\log q$, even when $q$ varies greatly across $V_2$.

We next control the off-diagonal entries. Write
$\boldsymbol{\beta}\prec\boldsymbol{\alpha}$ if $P_{\boldsymbol{\beta}}$ precedes
$P_{\boldsymbol{\alpha}}$ in the Gram--Schmidt order. Since $\mathcal L_AP_{\boldsymbol{\beta}}$
lies in the span of $P_{\boldsymbol{\beta}}$ and its predecessors,
\eqref{eq:legendre-parts} gives $\mathbf G_{\boldsymbol{\alpha}\boldsymbol{\beta}}=W_{\boldsymbol{\alpha}\boldsymbol{\beta}}$
for $\boldsymbol{\beta}\prec\boldsymbol{\alpha}$, and symmetry of $\mathbf G$ determines the
remaining off-diagonal entries. Together with
$\mathbf G_{\boldsymbol{\alpha}\boldsymbol{\alpha}}=\lambda_{\boldsymbol{\alpha}}+W_{\boldsymbol{\alpha}\boldsymbol{\alpha}}$,
this gives
\[
 \|\mathbf G\|_{\mathrm{HS}}^2
 =\sum_{\boldsymbol{\alpha}}(\lambda_{\boldsymbol{\alpha}}+W_{\boldsymbol{\alpha}\boldsymbol{\alpha}})^2
  +2\sum_{\boldsymbol{\beta}\prec\boldsymbol{\alpha}}W_{\boldsymbol{\alpha}\boldsymbol{\beta}}^2
 \le 2\sum_{\boldsymbol{\alpha}}\lambda_{\boldsymbol{\alpha}}^2+2\|W\|_{\mathrm{HS}}^2 .
\]
Bessel's inequality and $A^2\preceq A$ give
\[
 \sum_{\boldsymbol{\alpha}} W_{\boldsymbol{\alpha}\boldsymbol{\beta}}^2\le\|\nabla\log q\|_\infty^2\mathbf G_{\boldsymbol{\beta}\boldsymbol{\beta}},
 \qquad\text{so}\qquad
 \|W\|_{\mathrm{HS}}^2\le\|\nabla\log q\|_\infty^2\operatorname{tr}\mathbf G .
\]
It follows that
\begin{equation}\label{eq:local-trace}
 \operatorname{tr}\mathbf G\lesssim v^2 N_K,\qquad
 \|\mathbf G\|_{\mathrm{HS}}^2
 \lesssim v^4 N_K .
\end{equation}

\emph{3. Weighted error of the polynomial and its gradient.}
By \eqref{eq:coefficient-variance} and \eqref{eq:cube-energy},
\begin{align}
 \E\mathcal E(\widehat f-\Pi f)
 &\le \frac{1}{n_2}\E\operatorname{tr}((\mathbf G+v^2I_{N_K})H)\notag\\
 &\le \frac{1}{n_2}
  \left(\E\|\mathbf G+v^2I_{N_K}\|_{\mathrm{HS}}^2\,
        \E\|H\|_{\mathrm{HS}}^2\right)^{1/2}
 \lesssim \frac{v^2N_K}{n},\label{eq:polynomial-variance}
\end{align}
where the last step uses \eqref{eq:local-trace} and \eqref{eq:pilot-risk}.
To see the cost of differentiation, recall \eqref{eq:cube-energy} and
$A\succeq(3/4)I_d$ on $V_1$. For the centered fit $\widehat f-\Pi f$,
\eqref{eq:polynomial-variance} gives a weighted mean squared error bound
of order $N_K/n$ on $V_2$. For its gradient on $V_1$, the bound is of
order $v^2N_K/n$.

For the bias write $\Pi f-f_0=\Pi(f-f_*)+(f_*-f_0)$.
By $\E[1/q(x)]\lesssim1/f(x)$ in \eqref{eq:pilot-risk}, the distant
mass bound \eqref{eq:distant-cube} and the approximation
\eqref{eq:pilot-approximation},
\begin{equation}\label{eq:weighted-approximation}
 \begin{aligned}
 \E\|f-f_*\|_\omega^2
 &\lesssim\int_{V_2}\frac{f_1^2+e^{-10v}f_0^2}{f}\lesssim e^{-8v}\theta_Q,\\
 \E\mathcal E(f_*-f_0)&\lesssim v^2e^{-10v}\int_{V_2} f_0\le v^2e^{-10v}\theta_Q .
 \end{aligned}
\end{equation}
For any $g\in L^2(\omega)$, expanding $\Pi g$ in the basis $(P_{\boldsymbol{\alpha}})$ gives
$\mathcal E(\Pi g)\le(\operatorname{tr}\mathbf G+v^2)\|g\|_\omega^2$.
Applying this to $g=f-f_*$ and using \eqref{eq:local-trace} and
\eqref{eq:weighted-approximation} with $N_K\lesssim v^d$ gives
\begin{equation}\label{eq:polynomial-bias}
 \E\mathcal E(\Pi f-f_0)\lesssim v^{d+2}e^{-8v}\theta_Q\lesssim e^{-v}\theta_Q.
\end{equation}
Combining \eqref{eq:polynomial-variance} and \eqref{eq:polynomial-bias}
with \eqref{eq:local-degree} gives
\begin{equation}\label{eq:cube-polynomial-loss}
 \E\mathcal E(\widehat f-f_0)\lesssim v^{d+2}/n+e^{-v}\theta_Q .
\end{equation}

\emph{4. From the density to the score.}
Recall the set $\mathcal B$ in \eqref{eq:large-weight}.
Since $s_f$ is the average of $s_{f_0}$ and $s_{f_1}$ with weights
$f_0/f$ and $f_1/f$, convexity gives
\begin{equation}\label{eq:cube-score-split}
 f\|\widehat t-s_f\|^2\le f_0\|\widehat t-s_{f_0}\|^2+
                               f_1\|\widehat t-s_{f_1}\|^2.
\end{equation}
The integral of the second term over $V_1$ is at most
$C_d(1+T^2)e^{-8v}\theta_Q$ by \eqref{eq:distant-cube} and the clipping in
\eqref{eq:local-fit}. By \eqref{eq:nearby-score}, the first term on
$\mathcal B$ is at most $4T^2 f_0$, so \eqref{eq:large-weight} bounds
its expected integral.

On $V_1\setminus\mathcal B$, put $g\coloneqq\widehat f-f_0$.
If $\widehat f\ge f_0/2$, \eqref{eq:nearby-score} and nonexpansiveness of projection give
\[
 \|\widehat t-s_{f_0}\|\le
 \frac{\|\nabla g-g s_{f_0}\|}{\widehat f}
 \le\frac{2}{f_0}(\|\nabla g\|+T|g|).
\]
Otherwise use $\|\widehat t-s_{f_0}\|\le2T\le4T|g|/f_0$.
Since $q\lesssim f_0$ on this set and $A\succeq(3/4)I_d$ on $V_1$,
\begin{equation}\label{eq:comparable-density-loss}
 \int_{V_1\setminus\mathcal B}\|\widehat t-s_{f_0}\|^2 f_0
 \lesssim \int_{V_1}\frac{\|\nabla g\|^2+T^2|g|^2}{q}
 \lesssim\mathcal E(g).
\end{equation}
Taking expectations in \eqref{eq:comparable-density-loss} and using
\eqref{eq:cube-polynomial-loss} bounds the rest of \eqref{eq:cube-score-split}.
Since $T\lesssim v$,
$\E\int_{V_1}\|\widehat t-s_f\|^2 f\lesssim v^{d+2}/n+e^{-v}\theta_Q$.
Rescaling by \eqref{eq:cube-coordinates} proves \eqref{eq:cube-risk}.
\end{proof}

\section{Proof of the lower bound}\label{sec:lower}
The lower bound is built from a single-site construction,
Lemma~\ref{lem:local-prior} below. When $R=\sigma r\lesssim\sqrt{\log(en)}$
we apply the lemma at the origin. For larger $R$ we apply it
independently at well-separated sites in a spherical shell
(Section~\ref{sec:lower-sites}). Section~\ref{sec:local-prior} proves the
lemma. The lower bound for the radial class does not use
\eqref{eq:phi-convexity}.

\begin{lemma}[Hermite perturbations at one site]\label{lem:local-prior}
For $\tau>0$, let $G_0\coloneqq N(0,\tau I_d)$ and let
$\mathcal C_\tau$ be the class of probability laws $G$ satisfying
$1/2\le dG/dG_0\le3/2$.
For each integer $m\ge1$ there is a finitely supported prior on
$\mathcal C_\tau$ such that, for $G$ drawn from this prior, the Bayes
score risk satisfies
\begin{equation}\label{eq:local-bayes}
 \inf_{\widehat s}\E[R_{p_G}(\widehat s)]\ge b_m
 \coloneqq c_{d,\tau}\log^{d+1}(em)/m,\qquad p_G\coloneqq G*\varphi_d .
\end{equation}
The outer expectation averages over $G$. Given $G$, the training and
test observations are i.i.d.\ with density $p_G$. The infimum is over
estimators using at most $m$ training observations.
The bound is invariant under a common translation of the mixing laws.
\end{lemma}

Lemma~\ref{lem:local-prior} mirrors the local upper bound in
Proposition~\ref{prop:local-cube}. Take $n=m$, center $Q$ at the origin
and set $v=\ell^2=C\log(em)$ for a sufficiently large $C$ depending
only on $d,\tau$. Then \eqref{eq:cube-risk} bounds the risk on $Q$ by
a constant times $\log^{d+1}(em)/m$, matching \eqref{eq:local-bayes}.
For $G\in\mathcal C_\tau$, setting the estimate to zero outside $Q$
adds at most $\E[\|Z\|^2\mathbf 1_{\{Y\notin Q\}}]\lesssim_{d,\tau}m^{-1}$
by \eqref{eq:score-noise}, conditional Jensen's inequality and Gaussian
tails, since $dG/dG_0\le3/2$.

\subsection{Placing alternatives in the moment class}\label{sec:lower-sites}

\begin{proof}[Proof of the lower bound in Theorem~\ref{thm:general-phi}]
Step~1 treats $R^2\le M\log(en)$ with one site. Step~2 builds the
separated sites for larger $R$ and bounds the Bayes risk when the site
of each observation is revealed. Step~3 bounds the cost of hiding the
sites. We first fix the variance of the narrow Gaussian: for small
enough $\tau$,
\begin{equation}\label{eq:local-phi-moment}
 \sup_{G\in\mathcal C_\tau}\E_G\Phi(2\|U\|)
 \le(3/2)\E\Phi(2\sqrt\tau\,\|Z\|)\le2 .
\end{equation}
Indeed, the middle expression tends to $3/2$ by dominated convergence
and \eqref{eq:phi-growth}. Constants below may depend on $d$ and $\Phi$.

\emph{1. One site.}
By \eqref{eq:phi-critical} and \eqref{eq:R-volume}, $B\le1+F(r)=\log(en/R^d)$,
which is at most $\log(en)$ when $R\ge1$. If $R<1$, then $r<1$ since
$\sigma\ge1$, so $B\le1+F(1)$. In both cases $B\lesssim\log(en)$.
Suppose $R^2\le M\log(en)$
with $M$ fixed in Step~3. By \eqref{eq:local-phi-moment} and $\sigma\ge1$,
$\mathcal C_\tau\subset\mathcal P^{\mathrm{rad}}_\Phi(\sigma)$.
By \eqref{eq:R-volume} and \eqref{eq:local-bayes},
\begin{equation}\label{eq:single-site-rate}
 \frac{B^{1+d/2}}{\Phi(r)}
 =\frac{R^d B^{1+d/2}}n
 \lesssim_M\frac{\log^{d+1}(en)}n\lesssim b_n .
\end{equation}
Lemma~\ref{lem:local-prior} with $m=n$ and \eqref{eq:single-site-rate}
give the lower bound in \eqref{eq:phi-risk}.

\begin{figure}[!htb]
\centering
\includegraphics[width=.9\linewidth]{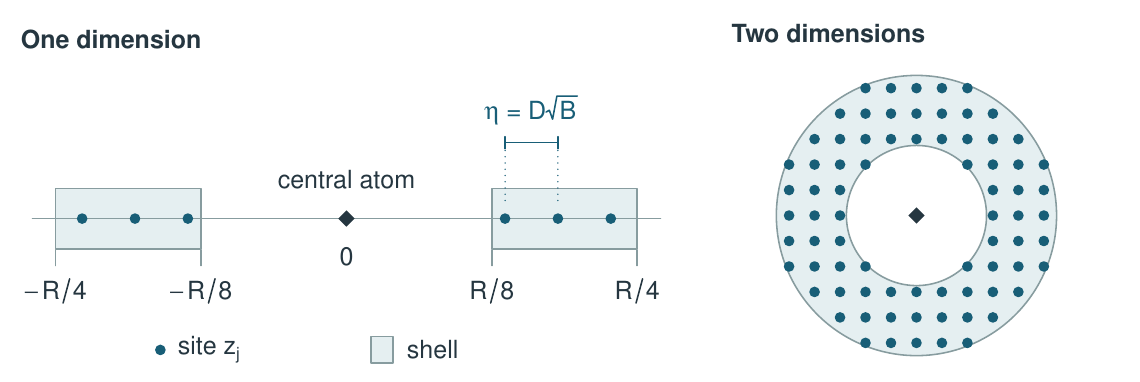}
\caption{Sites in the shell $R/8\le\|z\|\le R/4$ in one and two dimensions.
The dots mark lattice points of spacing $\eta=D\sqrt B$ and the diamond marks the atom at zero.}
\label{fig:lower-sites}
\end{figure}

\emph{2. Separated sites.}
Consider the remaining case and set
\begin{equation}\label{eq:separated-regime}
 R^2>M\log(en),\qquad \eta\coloneqq D\sqrt B,\qquad M\ge64^2dD^2,\quad D\ge1.
\end{equation}
Here $R^2>M\log(en)\ge M>1$, so $B\le\log(en)$ by Step~1, and
\eqref{eq:separated-regime} gives $R\ge64\sqrt d\,\eta$.
Take the points $z_1,\ldots,z_k$ of $\eta\mathbb Z^d$
in the shell $R/8\le\|z\|\le R/4$ (Figure~\ref{fig:lower-sites}).
This shell contains the cube of side $R/(16\sqrt d)$ centered at
$(3R/16)e_1$ and lies in a cube of side $R$. Thus
\begin{equation}\label{eq:site-count}
 k\asymp_d(R/\eta)^d=D^{-d}(R/\sqrt B)^d .
\end{equation}
Put an atom at $z_0\coloneqq0$ and assign mass $w$ to each noncentral site,
\begin{equation}\label{eq:sites}
 \mu\coloneqq(1-kw)\delta_0+w\sum_{j=1}^k\mathcal L(z_j+\widetilde U_j),\qquad
 w\coloneqq\varepsilon_{\mathrm{site}} e^{B/4}/n,\quad \widetilde U_j\sim G_j\in\mathcal C_\tau .
\end{equation}
Here $\widetilde U_j$ is an auxiliary draw at site $j$. Since $\|z_j\|\le R/4$ and $\sigma\ge1$,
\begin{equation}\label{eq:shifted-site-moment}
 \Phi(\|z_j+\widetilde U_j\|/\sigma)\le\Phi(\max\{r/2,2\|\widetilde U_j\|\})
 \le\Phi(r/2)+\Phi(2\|\widetilde U_j\|).
\end{equation}
By \eqref{eq:local-phi-moment} and \eqref{eq:shifted-site-moment},
$\E_{G_j}\Phi(\|z_j+\widetilde U_j\|/\sigma)\le\Phi(r/2)+2$.
From \eqref{eq:site-count}, \eqref{eq:sites}, \eqref{eq:R-volume} and \eqref{eq:phi-critical},
\begin{equation}\label{eq:site-moment}
 kw\Phi(r/2)\lesssim_d
 \varepsilon_{\mathrm{site}} D^{-d}B^{-d/2}e^{B/4}\frac{\Phi(r/2)}{\Phi(r)}
 =\varepsilon_{\mathrm{site}} D^{-d}B^{-d/2}e^{1-3B/4}.
\end{equation}
Since $B,D\ge1$, the right side of \eqref{eq:site-moment} is at most
$e^{1/4}\varepsilon_{\mathrm{site}}$. Hence we can choose
$\varepsilon_{\mathrm{site}}\in(0,1]$, depending only on $d$, so that
$kw\le kw\Phi(r/2)\le1/2$ for all $B\ge1$ and $D\ge1$. The radial moment of $\mu$ is then at most
$1+2kw\Phi(r/2)\le2$.

Draw $G_1,\ldots,G_k$ independently from the prior in Lemma~\ref{lem:local-prior}
for $m\coloneqq\lceil2e^{B/4}\rceil$. Independently of these laws, draw i.i.d.\
site labels $S_1,\ldots,S_n,S$ with $\Prob(S=0)=1-kw$ and
$\Prob(S=j)=w$ for $1\le j\le k$. Given the laws and labels,
$Y_1,\ldots,Y_n,Y$ are independent with respective densities
$p_{S_1},\ldots,p_{S_n},p_S$, where
\begin{equation}\label{eq:site-densities}
 p_0\coloneqq\varphi_d,\quad p_j(y)\coloneqq(G_j*\varphi_d)(y-z_j)\quad(1\le j\le k),
 \quad p_\mu=(1-kw)p_0+w\sum_{j=1}^k p_j .
\end{equation}
For $j\ge1$, the training count
$N_j\coloneqq\sum_{i=1}^n\mathbf 1_{\{S_i=j\}}\sim\operatorname{Bin}(n,w)$
is independent of $S$. Since $\E N_j=nw\le m/2$, we have
$\Prob(N_j\le m)\ge1/2$.
Reveal $S_1,\ldots,S_n,S$ to the estimator. Conditional on these labels,
the only training data informative about $G_j$ are $(Y_i)_{i:S_i=j}$.
Given the labels and $S=j$, the remaining training data are independent
of $G_j$, of $(Y_i)_{i:S_i=j}$ and of $Y$, so they act only as external
randomization, which cannot lower a Bayes risk.
Whenever $S=j\ge1$ and $N_j\le m$, Lemma~\ref{lem:local-prior} applies
to the translated prior at $z_j$. Thus the Bayes risk for estimating
the component score $s_{p_S}(Y)$ is at least
\begin{equation}\label{eq:component-risk}
 \sum_{j=1}^k w\,\Prob(N_j\le m)b_m\ge kwb_m/2 .
\end{equation}
By \eqref{eq:local-bayes}, $b_m\asymp B^{d+1}e^{-B/4}$. Hence
\eqref{eq:site-count}, \eqref{eq:sites} and \eqref{eq:R-volume} give
\begin{equation}\label{eq:sites-risk-scale}
 kwb_m\asymp D^{-d}\frac{R^d B^{1+d/2}}n
 =D^{-d}\frac{B^{1+d/2}}{\Phi(r)} .
\end{equation}

\emph{3. Hiding the labels.}
Fix the $G_j$. Differentiating \eqref{eq:site-densities} gives
$s_{p_\mu}(Y)=\E[s_{p_S}(Y)\mid Y]$. By independence of $(S,Y)$ and
the training sample, any estimator based only on $(Y_1,\ldots,Y_n,Y)$ satisfies
\begin{equation}\label{eq:label-loss-decomposition}
 \begin{gathered}
 \E\|\widehat s(Y)-s_{p_S}(Y)\|^2=R_{p_\mu}(\widehat s)+\Delta,\\
 \Delta\coloneqq\E\|s_{p_S}(Y)-s_{p_\mu}(Y)\|^2
       =\inf_g\E\|s_{p_S}(Y)-g(Y)\|^2 .
 \end{gathered}
\end{equation}
Take $g(y)\coloneqq s_{p_{\widehat\imath(y)}}(y)$, where the nearest site has index
$\widehat\imath(y)\coloneqq\min\argmin_{0\le i\le k}\|y-z_i\|$. Uniformly in $i$,
$\|s_{p_i}(y)\|\lesssim 1+\|y-z_i\|$. Indeed, by \eqref{eq:score-noise}
the score is the conditional mean of $-Z$. For $i\ge1$, the bounds $1/2\le dG_i/dG_0\le3/2$ imply
that the conditional law of $Z$ is dominated by three times its Gaussian counterpart
$N((y-z_i)/(1+\tau),\tau I_d/(1+\tau))$. For $i=0$ the score is $-y$.
Since $\|Y-z_{\widehat\imath(Y)}\|\le\|Y-z_S\|$, the squared error of
$g$ is at most $C(1+\|Y-z_S\|^2)$. It vanishes unless $\|Y-z_S\|\ge R/16$ for $S=0$ or
$\|Y-z_S\|\ge\eta/2$ for $S\ne0$. Since
$p_j(z_j+\cdot)\le(3/2)\varphi_{d,1+\tau}$ for $j\ge1$, integration gives
\begin{equation}\label{eq:label-error}
 \Delta\le Ce^{-cR^2}+Ckw e^{-cD^2B}.
\end{equation}
The constants $C,c$ in \eqref{eq:label-error} depend only on $d$ and
$\tau$, and so does the constant in $b_m\gtrsim e^{-B/4}$, which follows
from $b_m\asymp B^{d+1}e^{-B/4}$. Neither depends on $D$ or $M$, so we
may choose $D$ so that $Ce^{-cD^2B}\le b_m/8$ for all $B\ge1$.
Then choose $M$, subject to \eqref{eq:separated-regime}, so that
$Ce^{-cR^2}\le C(en)^{-cM}\le kwb_m/8$, using $kwb_m\gtrsim D^{-d}/n$,
which follows from \eqref{eq:sites-risk-scale} and $R,B\ge1$. The
constants are thus fixed in the order $\tau$, $\varepsilon_{\mathrm{site}}$,
$D$, $M$, and \eqref{eq:label-error} gives $\Delta\le kwb_m/4$.
Averaging \eqref{eq:label-loss-decomposition} over the prior and using
\eqref{eq:component-risk}, every estimator has Bayes risk at least
$kwb_m/2-kwb_m/4=kwb_m/4$ under the prior on $\mu$, which is of order
$B^{1+d/2}/\Phi(r)$ by \eqref{eq:sites-risk-scale}. Each mixing law in
the support of the prior lies in $\mathcal P^{\mathrm{rad}}_\Phi(\sigma)$
by Step~2, so this bounds $\mathcal R^{\mathrm{rad}}_n(\Phi,\sigma)$ from below.
\end{proof}

\subsection{Hermite perturbations at one site}\label{sec:local-prior}

\begin{proof}[Proof of Lemma~\ref{lem:local-prior}]
Step~1 constructs orthonormal score directions from Hermite functions.
Step~2 uses independent bits to select perturbations of $G_0$ and shows
that after $m$ observations the expected posterior variance of each bit
is at least $1/6$. Step~3 converts these posterior variances into the
Bayes score risk.
Under the reference law $U\sim G_0$, $Y\coloneqq U+Z$, write
$\bar p\coloneqq G_0*\varphi_d$, $\bar s\coloneqq s_{\bar p}$ and
$\mathcal K f(y)\coloneqq\E_{G_0}[f(U)\mid Y=y]$. Unless specified, function
norms are in $L^2(\bar p)$, so $\|g\|^2\coloneqq\int\|g(y)\|^2\bar p(y)\,dy$
for vector fields. Constants may depend on $d,\tau$.

\emph{1. Orthogonal score directions.}
In one dimension let $H_j$ be the probabilists' Hermite polynomial and set
\begin{equation}\label{eq:scalar-hermite-function}
 \zeta_\tau\coloneqq\left(\frac{2(1+\tau)}{\tau\sqrt{1+2\tau}}\right)^{1/2},\qquad
 \psi_j(x)\coloneqq\frac{\sqrt{\zeta_\tau}\,H_j(\zeta_\tau x)}{(2\pi)^{1/4}\sqrt{j!}}
 e^{-(\zeta_\tau x)^2/4}.
\end{equation}
Using the generating function $\sum_{j\ge0}H_j(x)t^j/j!=e^{xt-t^2/2}$,
a Gaussian computation shows that the functions in
\eqref{eq:scalar-hermite-function} satisfy
\citep[cf.][Lemma~9 and Appendix~A.1]{PW21}
\[
 \mathcal K\psi_j(y)=c_\tau\,\varrho^{j/2}\,\frac{H_j(\kappa_\tau y)}{\sqrt{j!}}\,e^{-\beta_\tau y^2},
 \qquad \varrho\coloneqq\frac{1-x_\tau}{1+x_\tau},\quad x_\tau\coloneqq(1+2\tau)^{-1/2},
\]
where $c_\tau>0$, $\kappa_\tau^2\coloneqq\sqrt{1+2\tau}/(1+\tau)$ and
$\beta_\tau\coloneqq\kappa_\tau^2/4-1/(4(1+\tau))>0$. Thus $e^{-2\beta_\tau y^2}\bar p(y)$ is
proportional to $e^{-\kappa_\tau^2y^2/2}$, under which the polynomials
$H_j(\kappa_\tau\,\cdot)$ are orthogonal with squared norms proportional to $j!$.
Since $H_j'=jH_{j-1}$ and $zH_j(z)=H_{j+1}(z)+jH_{j-1}(z)$,
\[
 \frac{d}{dy}\Bigl(H_j(\kappa_\tau y)e^{-\beta_\tau y^2}\Bigr)
 =\Bigl[\Bigl(\kappa_\tau-\frac{2\beta_\tau}{\kappa_\tau}\Bigr)jH_{j-1}(\kappa_\tau y)
   -\frac{2\beta_\tau}{\kappa_\tau}H_{j+1}(\kappa_\tau y)\Bigr]e^{-\beta_\tau y^2}.
\]
These identities and the inequality of \citet{Ind61}, which in the
present normalization reads $|H_j(z)|e^{-z^2/4}\le\sqrt{j!}$, give, for every $j\ge1$,
\begin{equation}\label{eq:scalar-hermite-images}
 \|\psi_j\|_\infty\lesssim_\tau1,\qquad
 \|\mathcal K\psi_j\|^2\asymp_\tau\varrho^j,\qquad
 \|(\mathcal K\psi_j)'\|^2\asymp_\tau j\varrho^j ,
\end{equation}
where the lower bound in the last relation uses $\beta_\tau>0$. The images are
orthogonal at distinct indices. Each derivative $(\mathcal K\psi_j)'$
lies in the span of $H_{j-1}(\kappa_\tau\,\cdot)e^{-\beta_\tau(\cdot)^2}$ and
$H_{j+1}(\kappa_\tau\,\cdot)e^{-\beta_\tau(\cdot)^2}$, so the derivatives at indices
$j\ne j'$ are orthogonal whenever $|j-j'|\ne2$, in particular when
$j,j'\in3\mathbb Z$. Take
$\Psi_{\boldsymbol{\alpha}}(x)\coloneqq\prod_{j=1}^d\psi_{\alpha_j}(x_j)$ for
\begin{equation}\label{eq:hermite-count}
 \boldsymbol{\alpha}\in\mathcal A_{K_{\mathrm H}}\coloneqq([K_{\mathrm H},2K_{\mathrm H}]\cap3\mathbb Z)^d,
 \qquad N_{\mathrm H}\coloneqq|\mathcal A_{K_{\mathrm H}}|\asymp_d K_{\mathrm H}^d,\qquad K_{\mathrm H}\ge6.
\end{equation}
Since $\mathcal K$ acts coordinatewise and each partial derivative acts
on one factor, scalar orthogonality and the spacing in \eqref{eq:hermite-count}
give orthogonal gradients $\nabla\mathcal K\Psi_{\boldsymbol{\alpha}}$. By \eqref{eq:scalar-hermite-images},
\begin{equation}\label{eq:hermite-image-norms}
 \|\mathcal K\Psi_{\boldsymbol{\alpha}}\|^2\asymp\varrho^{|\boldsymbol{\alpha}|},\qquad
 \|\nabla\mathcal K\Psi_{\boldsymbol{\alpha}}\|^2\asymp K_{\mathrm H}\varrho^{|\boldsymbol{\alpha}|}.
\end{equation}
Enumerate these indices as $\boldsymbol{\alpha}^{(1)},\ldots,\boldsymbol{\alpha}^{(N_{\mathrm H})}$ and put
\begin{equation}\label{eq:hermite-directions}
 \phi_i\coloneqq\frac{\Psi_{\boldsymbol{\alpha}^{(i)}}-\E_{G_0}\Psi_{\boldsymbol{\alpha}^{(i)}}}
                {\|\nabla\mathcal K\Psi_{\boldsymbol{\alpha}^{(i)}}\|},
 \qquad \boldsymbol\nu_i\coloneqq\nabla\mathcal K \phi_i .
\end{equation}
Since $\E_{\bar p}\mathcal K\Psi_{\boldsymbol{\alpha}}=\E_{G_0}\Psi_{\boldsymbol{\alpha}}$, centering
preserves gradients and can only decrease the norm of the image.
Thus the $\boldsymbol\nu_i$ in \eqref{eq:hermite-directions} are orthonormal.
Using \eqref{eq:scalar-hermite-images} and \eqref{eq:hermite-image-norms}
with $|\boldsymbol{\alpha}|\le2dK_{\mathrm H}$ gives
\begin{equation}\label{eq:hermite-direction-bounds}
 \|\mathcal K \phi_i\|^2\lesssim1/K_{\mathrm H},\qquad
 \|\phi_i\|_\infty\lesssim K_{\mathrm H}^{-1/2}\varrho^{-dK_{\mathrm H}}.
\end{equation}

\emph{2. Posterior variance of the bits.}
For $m$ sufficiently large, take
\begin{equation}\label{eq:hermite-parameters}
 K_{\mathrm H}\coloneqq\left\lfloor\frac{\log m}{8d\log(1/\varrho)}\right\rfloor,
 \qquad \varepsilon_m\coloneqq c_{\mathrm H}\sqrt{K_{\mathrm H}/m}.
\end{equation}
Draw $\mathbf u$ uniformly from $\{0,1\}^{N_{\mathrm H}}$ and set
\begin{equation}\label{eq:hermite-perturbation}
 \phi_{\mathbf u}\coloneqq\sum_i u_i \phi_i,\enspace dG_{\mathbf u}\coloneqq(1+\varepsilon_m \phi_{\mathbf u})dG_0,\enspace
 p_{\mathbf u}\coloneqq G_{\mathbf u}*\varphi_d=\bar p\,\Theta_{\mathbf u},\enspace \Theta_{\mathbf u}\coloneqq1+\varepsilon_m\mathcal K \phi_{\mathbf u} .
\end{equation}
By \eqref{eq:hermite-parameters}, $\varrho^{-dK_{\mathrm H}}\le m^{1/8}$.
Thus for large $m$, \eqref{eq:hermite-count} and \eqref{eq:hermite-direction-bounds} give
\begin{equation}\label{eq:hermite-uniform}
 \|\Theta_{\mathbf u}-1\|_\infty\le\varepsilon_m\|\phi_{\mathbf u}\|_\infty
 \le C_{d,\tau}\,c_{\mathrm H}\,K_{\mathrm H}^d m^{-3/8}\le1/64 .
\end{equation}
In particular each $G_{\mathbf u}$ belongs to $\mathcal C_\tau$.

For two vectors differing only at $i$, the densities differ by
$\pm\varepsilon_m\bar p\,\mathcal K \phi_i$. Both dominate $\bar p/2$
by \eqref{eq:hermite-uniform}, so \eqref{eq:hermite-direction-bounds}
bounds the one-observation $\chi^2$ divergence by
$2\varepsilon_m^2\|\mathcal K \phi_i\|^2\lesssim c_{\mathrm H}^2/m$.
Given $\mathbf u$, the training sample $\mathbf Y\coloneqq(Y_1,\ldots,Y_m)$ has law
$p_{\mathbf u}^{\otimes m}$. Fix $\mathbf u_{-i}\coloneqq(u_j)_{j\ne i}$ and write
\begin{equation}\label{eq:bit-sample-laws}
 P^{(0)}\coloneqq\mathcal L(\mathbf Y\mid \mathbf u_{-i},u_i=0),\qquad
 P^{(1)}\coloneqq\mathcal L(\mathbf Y\mid \mathbf u_{-i},u_i=1).
\end{equation}
For the laws in \eqref{eq:bit-sample-laws}, the product formula gives
$\chi^2(P^{(0)}\Vert P^{(1)})\le e^{Cc_{\mathrm H}^2}-1\le1$ for $c_{\mathrm H}$ small.
With $L\coloneqq dP^{(0)}/dP^{(1)}$, the posterior probability of $u_i=0$ given
$(\mathbf Y,\mathbf u_{-i})$ is $L/(1+L)$. Integrating the variance against
$(P^{(0)}+P^{(1)})/2$ and applying Jensen's inequality gives
\begin{equation}\label{eq:conditional-bit-error}
 \E[\operatorname{Var}(u_i\mid\mathbf Y,\mathbf u_{-i})\mid \mathbf u_{-i}]
 =\frac12\E_{P^{(0)}}\frac1{1+L}
 \ge\frac1{2(2+\chi^2(P^{(0)}\Vert P^{(1)}))}\ge\frac16 .
\end{equation}
Here $\E_{P^{(0)}} L=1+\chi^2(P^{(0)}\Vert P^{(1)})$. By \eqref{eq:conditional-bit-error}
and the law of total variance,
\begin{equation}\label{eq:bit-variance}
 \E\operatorname{Var}(u_i\mid\mathbf Y)
 \ge\E\operatorname{Var}(u_i\mid\mathbf Y,\mathbf u_{-i})\ge1/6 .
\end{equation}

\emph{3. Bayes score risk.}
Extend \eqref{eq:hermite-perturbation} to $\mathbf a\in[0,1]^{N_{\mathrm H}}$ and let
$\bar{\mathbf u}\coloneqq\E[\mathbf u\mid\mathbf Y]$, so $\bar u_i=\Prob(u_i=1\mid\mathbf Y)$.
Given $\mathbf u$, $Y$ is independent of $\mathbf Y$.
By affinity in $\mathbf a$, the density of $Y$ given $\mathbf Y$ is
$\E[p_{\mathbf u}(y)\mid\mathbf Y]=p_{\bar{\mathbf u}}(y)$.
Differentiating this finite mixture gives
\begin{equation}\label{eq:posterior-score}
 \E[s_{p_{\mathbf u}}(Y)\mid\mathbf Y,Y]
 =\frac{\E[\nabla p_{\mathbf u}(y)\mid\mathbf Y]}{\E[p_{\mathbf u}(y)\mid\mathbf Y]}
 \bigg|_{y=Y}=s_{p_{\bar{\mathbf u}}}(Y).
\end{equation}
Subtracting $\bar s(Y)$ in \eqref{eq:posterior-score} and using conditional
orthogonality gives the Bayes risk
\begin{equation}\label{eq:posterior-risk}
 \E[J(\mathbf u)-J(\bar{\mathbf u})],\qquad
 J(\mathbf a)\coloneqq\int\|s_{p_{\mathbf a}}-\bar s\|^2p_{\mathbf a}
     =\varepsilon_m^2\int\frac{\|\sum_i a_i \boldsymbol\nu_i\|^2}{\Theta_{\mathbf a}}\,\bar p .
\end{equation}
Indeed, $s_{p_{\mathbf a}}-\bar s=\nabla \Theta_{\mathbf a}/\Theta_{\mathbf a}$ and
$\nabla \Theta_{\mathbf a}=\varepsilon_m\sum_i a_i \boldsymbol\nu_i$ by \eqref{eq:hermite-directions}
and \eqref{eq:hermite-perturbation}.
By affinity, \eqref{eq:hermite-uniform} extends to $\mathbf a\in[0,1]^{N_{\mathrm H}}$,
so $|1/\Theta_{\mathbf a}-1|\le1/63$. Orthonormality then gives
$|J(\mathbf a)-\varepsilon_m^2\|\mathbf a\|^2|\le\varepsilon_m^2N_{\mathrm H}/63$.
Since $\E[\|\mathbf u\|^2-\|\bar{\mathbf u}\|^2]=\sum_i\E\operatorname{Var}(u_i\mid\mathbf Y)$,
the Bayes risk in \eqref{eq:posterior-risk} is at least
\[
 \varepsilon_m^2\left(\sum_i\E\operatorname{Var}(u_i\mid\mathbf Y)
                   -\frac{2N_{\mathrm H}}{63}\right)
 \ge\left(\frac16-\frac2{63}\right)\varepsilon_m^2N_{\mathrm H}
 \gtrsim_{d,\tau}\frac{\log^{d+1}(em)}m .
\]
The two inequalities use \eqref{eq:bit-variance} and
$\varepsilon_m^2 N_{\mathrm H}\asymp K_{\mathrm H}^{d+1}/m$ from \eqref{eq:hermite-count} and
\eqref{eq:hermite-parameters}, respectively.
This proves \eqref{eq:local-bayes} for all $m$ above a threshold
$m_0(d,\tau)$. Since an estimator may ignore observations, the prior
constructed for $m_0$ gives a constant lower bound for every $m<m_0$,
and decreasing $c_{d,\tau}$ covers these finitely many $m$. Finally,
$s_{g(\cdot-z)}(y)=s_g(y-z)$, so subtracting $z$ from the training and
test observations preserves the risk under a common shift by $z$.
\end{proof}

\section*{Funding}
{\raggedright This research was supported in part by the National Science Foundation
under~award~\mbox{DMS-2515510}.\par}

\section*{Statement on AI use}
In an NSF proposal submitted in July 2024, the author proposed using an
interpolation inequality to upper-bound the score risk. Around
November 2025, the author wrote an interpolation proof for the one-dimensional case.
From September through December 2026, OpenAI's GPT models extended the
author's proof in stages and suggested the local-to-global transfer
strategy, which ultimately led to the matching upper and lower bounds.
Anthropic's Claude models
were used to independently audit the proofs, edit the manuscript, check
references and write the figure scripts. The author independently
reviewed the work and takes full responsibility for the manuscript.

\bibliographystyle{plainnat}
\bibliography{references}
\end{document}